\documentclass[a4paper,11pt]{amsart}
\usepackage[hmargin=27mm,vmargin=26mm]{geometry}
\usepackage{amsmath,amssymb,amsthm,microtype}
\usepackage[hidelinks,pdftitle={Rank rigidity for Hadamard spaces},pdfauthor={Nicola Cavallucci, Alexander Lytchak, Stephan Stadler}]{hyperref}
\numberwithin{equation}{section}
\def\R{\mathbb R}
\def\N{\mathbb N}
\def\Ga{\Gamma}
\def\ga{\gamma}
\def\eps{\epsilon}
\def\ol{\overline}
\def\si{\sigma}
\def\Si{\Sigma}
\def\tits{\partial_T}
\def\geo{\partial_\infty}
\def\Isom{\operatorname{Isom}}
\newcommand{\EE}{\mathcal E}
\newcommand{\ip}[2]{\langle #1,#2\rangle}
\DeclareMathOperator{\Dual}{Dual}
\DeclareMathOperator{\Ant}{Ant}
\DeclareMathOperator{\conv}{conv}
\DeclareMathOperator{\spn}{span}
\DeclareMathOperator{\pr}{pr}
\DeclareMathOperator{\id}{id}
\newtheorem{thm}{Theorem}[section]
\newtheorem{lem}[thm]{Lemma}
\newtheorem{prop}[thm]{Proposition}
\newtheorem{cor}[thm]{Corollary}
\allowdisplaybreaks[2]
\renewcommand{\filbreak}{\par\penalty-100\relax}
\DeclareMathOperator{\diam}{diam}
\newtheorem{introthm}{Theorem}

\title{Rank rigidity for Hadamard spaces}
\author[N. Cavallucci]{Nicola Cavallucci}
\address{D\'epartement de Math\'ematiques, Universit\'e de Fribourg,
Chemin du Mus\'ee 23, CH-1700 Fribourg, Switzerland}
\email{n.cavallucci23@gmail.com}
\author[A. Lytchak]{Alexander Lytchak}
\address{Institute of Algebra and Geometry, Karlsruhe Institute of Technology,
Englerstr.\ 2, 76131 Karlsruhe, Germany}
\email{alexander.lytchak@kit.edu}
\author[S. Stadler]{Stephan Stadler}
\address{Institut f\"ur Mathematik, Universit\"at Paderborn,
Warburger Str.\ 100, 33098 Paderborn, Germany}
\email{sstadler@math.uni-paderborn.de}
\date{}

\begin{document}
\begin{abstract}
Let $X$ be a nontrivial locally compact and geodesically complete
CAT(0) space admitting a geometric group action. We show that $X$
either contains a periodic geodesic of rank one, is a Riemannian
symmetric space or a Euclidean building of higher rank, or splits as
a nontrivial metric product. 
\end{abstract}
\maketitle

\section{Introduction}

\subsection{Main results}

The geometry of nonpositive curvature is governed by the interplay between Euclidean and hyperbolic geometry. On a closed negatively curved manifold, the geodesic flow exhibits exponential contraction and expansion transverse to its trajectories. By contrast, in a Euclidean plane one can move a geodesic in a perpendicular direction and follow it forever at constant distance.

A guiding principle, in the spirit of Gromov's work on nonpositive curvature, is that hyperbolic phenomena should persist in directions transverse to maximal flats, that is, maximal isometrically embedded Euclidean spaces. This principle is realized in higher rank symmetric spaces of noncompact type. Every geodesic lies in a maximal flat, and along regular geodesics exponential contraction and expansion occur transverse to the neutral directions arising from the flat.

A singular counterpart to symmetric spaces is provided by the Euclidean buildings introduced by Bruhat and Tits in their study of algebraic groups over nonarchimedean local fields. While buildings of rank one are metric trees, higher rank buildings exhibit a remarkable interplay between Euclidean geometry and branching. Their maximal flats, called apartments, fit together along distinguished hyperplanes, called walls. The parallel set of a wall splits as the metric product of the wall and a metric tree. Thus, even in higher rank, hyperbolic geometry is reflected in the transverse structure of the space.

The theory of CAT(0) spaces provides a common framework for these smooth and singular geometries. A fundamental manifestation of the interplay between Euclidean and hyperbolic geometry is the Flat Plane Theorem: a proper cocompact CAT(0) space is Gromov hyperbolic precisely when it contains no isometrically embedded Euclidean plane \cite[Theorem~III.H.1.5]{BH}. At the opposite extreme, what happens when every complete geodesic bounds a flat half-plane? The Rank Rigidity Conjecture predicts that, in the presence of sufficient global symmetry, this abundance of Euclidean geometry forces the space either to split as a nontrivial metric product or to be one of the higher rank geometries described above.

In the Riemannian setting the rank of a geodesic is the dimension
of the space of parallel Jacobi fields along it. The higher rank
rigidity theorem of Ballmann \cite{B_higher} and, independently,
Burns--Spatzier \cite{BS_higher} asserts that an irreducible Hadamard
manifold admitting a compact quotient is a Riemannian symmetric space
of noncompact type if every geodesic has rank at least two. Their work
was preceded by the structure theory developed by Ballmann, Brin,
Eberlein and Spatzier \cite{BBE,BBS}; see also
\cite[Chapter~IV]{Ballmann} and \cite{EH_diff}. Rank rigidity recognizes
the geometries associated with semisimple groups from intrinsic
geometric properties, without an a priori algebraic structure.

In this paper we extend rank rigidity from Hadamard manifolds to
Hadamard spaces. By a \emph{Hadamard space} we mean a locally compact
and geodesically complete CAT(0) space. Here geodesic completeness means
that every nonconstant geodesic segment extends to a complete geodesic.
We always assume that the space contains more than one point.
A \emph{flat} is an isometrically embedded Euclidean space.
A complete geodesic (a line) is said to have \emph{rank one} if it does
not bound a flat half-plane, and a Hadamard space has \emph{higher rank}
if every line bounds a flat half-plane. An isometric action of a discrete
group $\Ga$ on $X$ is called \emph{geometric} if it is properly
discontinuous and cocompact (see Section~\ref{sec:dynamics}).
A line $c:\R\to X$ is called $\Ga$-periodic if there exist
$\ga\in\Ga$ and $s>0$ such that $\ga c(t)=c(t+s)$ for all $t\in\R$.

\begin{introthm}\label{thm:rank-rigidity}
Let $X$ be a Hadamard space and let $\Ga$ act geometrically on $X$. Then one of the following holds.
\begin{enumerate}
\item $X$ contains a $\Ga$-periodic geodesic of rank one.
\item $X$ is a Riemannian symmetric space of higher rank or a
Euclidean building of higher rank.
\item $X$ splits as a nontrivial metric product.
\end{enumerate}
\end{introthm}

Theorem~\ref{thm:rank-rigidity} settles the Rank Rigidity Conjecture
for geometric group actions. In particular, it settles the
geometric-action case of the Closing Lemma and of the Diameter
Rigidity Conjecture of Ballmann and Buyalo \cite{BB08}. The latter
conjectures were formulated more generally for properly discontinuous
actions whose limit set is the entire ideal boundary. Recall that the
ideal boundary $\geo X$ consists of asymptote classes of geodesic
rays, endowed with the cone topology given by convergence of rays on
bounded intervals. The limit set consists of the accumulation points
of an orbit in $\geo X$. The Tits angle $\angle_T$ is the supremum of
angles between the rays representing two ideal points, taken over all
basepoints. The associated length metric is the Tits metric
$|\cdot,\cdot|_T$; equipped with it, the ideal boundary is called
the Tits boundary $\tits X$ (see Section~\ref{sec:ideal-boundary}).
A Hadamard space of higher rank has Tits diameter $\pi$, since two
points at Tits distance greater than $\pi$ are joined by a rank one
line \cite[Proposition~II.9.21]{BH}.

Rank rigidity has been established for several classes of singular
spaces. For two-dimensional piecewise smooth polyhedra and
three-dimensional Euclidean polyhedra the results are due to
Ballmann and Brin \cite{BaBr_orbi,BB_rr}. Caprace and Sageev
\cite{CS_rr} proved rank rigidity for finite-dimensional CAT(0) cube
complexes (see also \cite{Bregman}). Without assuming any
polyhedral structure, rigidity was established in \cite{no3} for
spaces without $3$-flats, and in \cite{higherI,higherII} for spaces
of higher rank containing suitable periodic flats.
Ricks \cite{Ricks1} studied rank rigidity for spaces with
one-dimensional Tits boundaries by analyzing minimal sets at infinity.

\subsection{The duality condition}
In the smooth theory, recurrence of the geodesic flow plays an essential
role. The natural substitute for recurrence in Hadamard spaces is the
duality condition of Chen and Eberlein \cite{CE}. Two ideal points $\xi,\eta$ of a Hadamard space $X$ are called $\Ga$-dual for a group of isometries
$\Ga$ if there exists a sequence $(\ga_i)$ in $\Ga$ such that
$\ga_i^{-1}o\to\xi$ and $\ga_i o\to\eta$ for some $o\in X$. We say
that $\Ga$ satisfies the \emph{duality condition} if the endpoints
of every complete geodesic in $X$ are $\Ga$-dual. Equivalently, the
$\Ga$-recurrent lines are dense in the space of parametrized lines
with the topology of locally uniform convergence
\cite[Corollary~III.1.5]{Ballmann}. Here a line $c$ is $\Ga$-recurrent
if there exist $t_i\to\infty$ and $\ga_i\in\Ga$ such that
$\ga_i c(t_i+\cdot)\to c$.

For a Hadamard manifold, the duality condition holds whenever
the group acts properly discontinuously and with finite covolume
\cite[p.~39]{Ballmann}, by invariance of the Liouville measure and
Poincar\'e recurrence. For general Hadamard spaces there is no
corresponding immediate argument. In his lectures
\cite[p.~7, Problems~2 and~3]{Ballmann}, Ballmann therefore separated
two problems: to establish higher rank rigidity assuming duality,
and to deduce duality from a geometric group action. Our proof
is divided correspondingly. We state the result under the
duality condition without requiring the group to act geometrically.
Recall that a Hadamard space is called cocompact
if its isometry group $\Isom(X)$ acts cocompactly, i.e.\ some compact
subset of $X$ meets every $\Isom(X)$-orbit.

\begin{introthm}\label{thm:rr-duality}
Let $X$ be a cocompact Hadamard space and suppose that
$\Ga\leq\Isom(X)$ satisfies the duality condition. Then $X$
contains a $\Ga$-periodic geodesic of rank one, splits as a nontrivial
metric product or is a Riemannian symmetric space of higher rank or
a Euclidean building of higher rank.
\end{introthm}

\subsection{Reduction to two assertions}

To remove the duality assumption for geometric group actions, we
study minimal sets at infinity. The connection to rigidity is
provided by symmetric sets. A subset of $\geo X$ is called \emph{symmetric}
if, for every line in $X$, either both or none of its ideal endpoints
belong to the subset. By \cite[Theorem~A]{ideal}, a cocompact Hadamard
space whose ideal boundary contains a nonempty proper closed symmetric
subset is a Riemannian symmetric space, a Euclidean building or splits
as a nontrivial metric product. Here and below closedness in the ideal
boundary refers to the cone topology. The significance of such sets
for rigidity goes back to Eberlein's work on symmetry diffeomorphisms
\cite{Eberlein88,EH_diff}. In the metric setting, the result on ideal
symmetric sets builds on the boundary rigidity theorems of Leeb
\cite{Leeb} and Lytchak \cite{Lyt05}.

For a group of isometries $\Ga$, we call an ideal point \emph{minimal}
if its $\Ga$-orbit closure is a minimal nonempty closed invariant set,
i.e.\ it contains no proper nonempty closed invariant subset.
Two ideal points are called \emph{opposite} if they are the endpoints of
a line and \emph{antipodal} if their Tits angle is $\pi$, equivalently
their Tits distance is at least $\pi$ (see
Section~\ref{sec:ideal-boundary}). Opposite points are antipodal.
A Hadamard space is irreducible if it does not split as a product of
two spaces each containing more than one point. Our first main
step is the following.

\begin{introthm}\label{thm:main}
Let $X$ be an irreducible non-Euclidean Hadamard space with a geometric
group action $\Ga\curvearrowright X$. Then $\geo X$ contains a pair
of antipodal minimal points.
\end{introthm}

Our second main step concerns the case of a minimal action at
infinity, i.e.\ every orbit in $\geo X$ is dense.

\begin{introthm}\label{prop:rr-minimal}
Let $X$ be a cocompact Hadamard space in which every line bounds a
flat half-plane. If $\Isom(X)$ acts minimally on $\geo X$, then $X$
is isometric to a Euclidean space.
\end{introthm}

We explain how these two assertions imply the rank rigidity theorems.
We use two observations from Sections~\ref{sec:dynamics}
and~\ref{sec:limit-operators}. Under the duality condition every ideal
point is minimal \cite[Proposition~III.1.9]{Ballmann}. If  $M,N$ are minimal sets containing a pair
of antipodes, then $M\cup N$ is symmetric. Moreover, if
$M\cup N=\geo X$, the group satisfies the duality condition.  Thus a single antipodal
pair of minimal points suffices: either we obtain rigidity from a
proper symmetric set, or we have duality.

\begin{proof}[Proof of Theorems~\ref{thm:rank-rigidity} and~\ref{thm:rr-duality}]
A nontrivial product of Hadamard spaces and the higher rank
symmetric spaces and Euclidean buildings contain no rank one line.
In a nontrivial product of Hadamard spaces every line lies in a
flat plane, by extending its coordinate geodesics to lines in the
factors. In the two model cases every line lies in a flat of maximal
dimension (see \cite[Chapter~IV]{Ballmann} and \cite[Section~4]{KL}). We may therefore assume
that $X$ is irreducible. If $X$ is Euclidean, then $X=\R$, and either cocompactness of
the $\Ga$-action or the duality condition implies that $\Ga$ contains
a nontrivial translation. Thus we may assume that $X$ is non-Euclidean.

Under the assumptions of Theorem~\ref{thm:rank-rigidity}, every ideal
point admits a dual point by cocompactness and we can choose a pair
of antipodal minimal points by Theorem~\ref{thm:main}. Under the
assumptions of Theorem~\ref{thm:rr-duality}, choose the endpoints of
any line, which are minimal by duality. Denote the orbit closures
of the two points by $M$ and $N$, respectively.

If $M\cup N$ is a proper subset of $\geo X$, then it is nonempty,
closed and symmetric by Lemma~\ref{lem:minimal-pair}. Hence $X$
is a Riemannian symmetric space or a Euclidean building by
\cite[Theorem~A]{ideal} and irreducibility. Its rank is at least two,
since in either rank one case every two distinct ideal points are
the endpoints of a line.

If $M\cup N=\geo X$, then $\Ga$ satisfies the duality condition,
so if $c$ is a rank one line, choose a sequence showing duality
of $c(-\infty)$ and $c(+\infty)$. By Ballmann's closing argument
\cite[Lemmas~III.3.1 and~III.3.2]{Ballmann}, the elements of the
sequence, for sufficiently large indices, have rank one axes.
This gives the rank one alternative. We may therefore suppose
that every line bounds a flat half-plane.
In particular, every two ideal points that are endpoints of a line
are joined by a Tits semicircle. Such points lie in the same minimal
set, since the semicircle is connected in the cone topology and
distinct minimal sets are disjoint. Also each point of $M$ has
an opposite in $N$ by Lemma~\ref{lem:minimal-pair} and geodesic
completeness. Hence $M=N=\geo X$. In particular, the full isometry
group acts minimally on $\geo X$. Theorem~\ref{prop:rr-minimal}
implies that $X$ is Euclidean, a contradiction.
\end{proof}

\subsection{Ideas of proof}

Both parts of the proof use limit operators, introduced into the study
of boundary dynamics of CAT(0) groups by Guralnik and Swenson
\cite{GS}. These are elements of the pointwise closure of the group
in the space of maps of the ideal boundary, with the cone topology.
Limit operators are $1$-Lipschitz with respect to the Tits angle.
A subset of the boundary is called incompressible if all limit
operators preserve the Tits angles between its points. We show in
Section~\ref{sec:incompressibility} that a pair $\xi,\eta$ is
incompressible if and only if
\[
         \angle_x(\xi,\eta)=\angle_T(\xi,\eta)
                        \qquad\text{for all }x\in X.
\]
Here $\angle_x$ is the angle between the rays based at $x$ and
$\angle_T$ is their Tits angle. The equality at all basepoints also
plays a role in the smooth theory of rank rigidity
\cite[Proposition~3.1]{EH_diff}.

In Section~\ref{sec:recurrent-flats}, recurrence of parametrized flats
allows us to construct a limit operator retracting the ideal boundary
onto the Tits boundary $\Si$ of a flat of maximal dimension.
Choosing an inclusion-minimal image of $\Si$ under limit operators
mapping $\Si$ into itself, we obtain an incompressible spherically
convex set $K\subset\Si$ which consists of minimal points and meets
every minimal set. Limit operators also give rise to a compact group
$J$ of isometries of $K$. These constructions are used in both parts
of the proof.

\emph{Antipodal minimal points.}
We argue by contradiction and suppose that there are no antipodal
minimal points. Then $K$ lies in an open hemisphere of $\Si$, so
$J$ has a fixed point in $K$. In Section~\ref{sec:finite-trace}
we minimize the diameters of the minimal sets represented by
such fixed points. A variation of the diameter, together with a
sequence of isometries contracting the intersection with $\Si$ in
both directions, gives a spherical problem: in a finite-dimensional
CAT(1) space one obtains two full-dimensional round spheres identified
by an isometry $z\mapsto z'$, and a compact subset $D$ of the first
sphere, of diameter $\theta\in(\pi/2,\pi)$, such that
\[
                   (\cos\theta)D\subset\conv D .
\]
Here $\conv$ is the Euclidean convex hull in the ambient Euclidean
space of the first sphere. This is the pointwise extremality condition
introduced by Katz \cite{Ka89} for finite subsets of spheres in a
slightly different form; see Section~\ref{sec:pointwise}.
The simultaneous contraction in both directions imposes a further
condition: the antipodes of each $a\in D$ in the second sphere are
precisely $(-D)'$, and those of each $a'$ in the first are $-D$, the
antipodal image of $D$ in the first sphere. The spherical rigidity
theorem, proved in Section~\ref{sec:spherical} independently of the
dynamics of CAT(0) groups, says that under these hypotheses $D$ is finite.
This implies that the chosen minimal set has finite intersection with $\Si$.

In the one-dimensional setting the finiteness of such intersections is the
starting point of Ricks' analysis \cite{Ricks1}. In higher dimensions,
finiteness has important geometric consequences. We show in
Section~\ref{sec:local-inc} that pairs of ideal points near a point
of a minimal set with finite intersection are incompressible whenever one
point belongs to this set. This is reminiscent of the angle lemma of
Eberlein--Heber in the Riemannian proof of rank rigidity
\cite[Lemmas~4.2 and~4.3]{EH_diff}. By studying successive circumcenters
we show that $K$ has nonempty spherical interior and is a spherical
polytope (Section~\ref{sec:chambers}). Every line pointing towards
an interior point of $K$ is contained in a flat whose ideal boundary
contains $K$.

In Section~\ref{sec:singular-spheres} we complete the proof of
Theorem~\ref{thm:main} by studying singular spheres in the sense of
\cite[Section~5.1]{higherII} and \cite[Definition~3.5]{ideal}.
These are codimension-one spheres along which three hemispheres
fit together, any two forming a round sphere. We show that the
facets of $K$ are supported by singular spheres and that the facet
reflections preserve the family of round spheres with marked
isometric copies of $K$. It follows that the reflected copies of
$K$ cover $\Si$, contradicting the absence of antipodal minimal points.

\emph{Minimal actions at infinity.}
In the proof of Theorem~\ref{prop:rr-minimal} we suppose that $X$
is not Euclidean. Minimality of the action at infinity implies
that every pair of ideal points is dual for the full isometry group.
The set $K$ constructed in Section~\ref{sec:recurrent-flats} is in
this case a single point, so one can contract entire round spheres
at infinity to a point. On the other hand, higher rank imposes
constraints on this contraction.

Under the duality condition, the work of Ontaneda and Ricks
\cite{OR} supplies a recurrent line whose parallel set is an
$r$-flat, $r\geq2$. Following rays towards one of its endpoints
and recentering by isometries yields in the limit a $1$-Lipschitz
map to $\R^r$, which is isometric on every flat having that
endpoint at infinity. By minimality and a compactness argument
we obtain, for every $\xi\in\geo X$, such a map with the property
that every line pointing towards $\xi$ lies in an $r$-flat
on which the map restricts to an isometry
(Section~\ref{sec:euclidean-sections}).

The main geometric estimate (Section~\ref{sec:rr-rays}) concerns
rays asymptotic to a flat $F$ of maximal dimension $n$. We show
that one can choose $F$ and a nonempty open subset of $\tits F$
such that, outside an exceptional set of ideal points, every ray
pointing towards this subset eventually comes within a uniform
distance of $F$. More precisely, we parametrize the ideal points by
nonzero vectors in an open ball in $\R^n$ using a parametrization of $F$;
the exceptional vectors form a set of vanishing $(n-1)$-dimensional
Hausdorff measure.

The proof of this estimate draws on the study of singular spheres
in the Tits boundary of a periodic flat in \cite[Section~4]{higherI}.
There, a sequence of $d$-dimensional flat half-spaces orthogonal
to the periodic flat and with pairwise nonparallel boundary flats
gives rise to a $(d+1)$-dimensional orthogonal flat half-space.
Here we use the geometry of intersecting parallel sets at a fixed
distance from $F$. In place of periodicity we use recurrence
of parametrized flats in a compact minimal family under the
translation action.

We first consider lines that stay outside a fixed neighborhood
of $F$ and are parallel to lines in $F$. A packing argument shows
that, for a generic flat in the family, their directions lie in
finitely many hyperplanes and countably many subspaces of codimension
at least two.
The difficulty in passing to rays is to produce a parallel line
while keeping the flat fixed. We do this by counting directions
as we move the origin in $F$. The argument applies to proper
cocompact CAT(0) spaces without any assumption on the dynamics at
infinity.

Finally, in Section~\ref{sec:rr-lift}, we use the maps to $\R^r$
to control differences of Busemann functions centered at ideal
points of $\tits F$. For a suitable collection of points in $X$,
these differences, complemented by $n-r$ Euclidean coordinates,
define a Lipschitz map from an open subset of $\R^n$ to $\R^n$.
The contraction at infinity makes one coordinate almost constant,
whereas the estimate on asymptotic rays provides local inverses
with a uniform Lipschitz bound outside the exceptional set.
Lifting a segment in that coordinate direction, avoiding the image
of the exceptional set, yields the desired contradiction. This
part uses only the common results from
Sections~\ref{sec:preliminaries} and~\ref{sec:recurrent-flats}.

\section*{History of the proof and use of AI}

For several years the third author had been working on rank rigidity
for Hadamard spaces. His approach combined generalizations of the
boundary rigidity theorems of Leeb \cite{Leeb} and the second author
\cite{Lyt05} with methods from geometric measure theory, in particular
the use of area-minimizing currents. This led to a proof in rank two
\cite{no3}, which has been submitted for publication. He subsequently
extended the method to ranks three and four. The argument did not
require the duality condition. In fact, the third author doubted that
one could deduce this condition from a geometric group action.

With the help of \mbox{GPT-6.3}, the first author then found a complete
proof of the conjecture in arbitrary rank. In particular, he proved
that every geometric group action on a Hadamard space satisfies the
duality condition. The resulting manuscript was approximately
200 pages long.

We subsequently worked through the arguments together and completely
reorganized and rewrote the proof. We also used AI in preparing the
manuscript. For the proof of Theorem~\ref{thm:rank-rigidity} given here,
we need only the part of the argument for automatic duality that
yields Theorem~\ref{thm:main}. As our understanding of the proof
deepens, we may revise the exposition further.

\section*{Funding}

The first author acknowledges support from the Swiss National Science
Foundation through grants 200021-204501
(\emph{Regularity of sub-Riemannian geodesics and applications})
and 212867.

\section{Preliminaries}\label{sec:preliminaries}

We collect some facts about spherical geometry and dynamics at infinity.
In particular, we describe how pulling from an ideal point acts on
the boundary and on parallel sets. We then characterize incompressible
pairs by the angles they subtend at points of the space.

\subsection{Notation and conventions}
General references for this section are \cite{Ballmann,BH,KL,Kleiner}.
We denote by $|x,y|$ the distance between two points in a metric space.
For a nonempty subset $A$ we write $|x,A|$ for the infimum of the
distances from $x$ to points in $A$. The Hausdorff distance $|A,B|_H$ is the
maximum of $\sup_{a\in A}|a,B|$ and $\sup_{b\in B}|b,A|$.
In particular, $|x,A|_H=\sup_{a\in A}|x,a|$.
Open and closed balls of radius $r$ around $x$ are denoted by $B_r(x)$
and $\ol B_r(x)$, respectively. We write $\mathcal H^k$ for
$k$-dimensional Hausdorff measure. A set is $\eps$-separated if
distinct points are at distance at least $\eps$. An $\eps$-net
is a set whose closed $\eps$-balls cover the space in question.
For $C\geq0$, we say that $A$ is $C$-dense in $B$ if
$A\subset B$ and $|b,A|\leq C$ for every $b\in B$; we say that
$A$ is coarsely dense in $B$ if such a finite $C$ exists.

A \emph{geodesic} is an isometric embedding of an interval.
Geodesics defined on $[0,\infty)$ and $\R$ are called \emph{rays}
and \emph{lines}, respectively. We write $xy$ for the geodesic segment
joining $x$ to $y$ if it is unique. We call a metric space
\emph{geodesically complete} if every nonconstant geodesic segment
extends to a local geodesic defined on $\R$, i.e.\ a map which
is a geodesic on a neighborhood of each point.

Put $D_0=\infty$ and $D_1=\pi$. For $\kappa=0,1$ a complete metric
space is CAT($\kappa$) if points at distance less than $D_\kappa$
can be joined by a geodesic and geodesic triangles of perimeter
less than $2D_\kappa$ are no thicker than their comparison triangles
in the simply connected model surface of curvature $\kappa$.
In particular, segments of length less than $D_\kappa$ are unique
\cite[Chapter~II.1]{BH}.

The angle between two geodesics starting at $p$ is the limit of
the Euclidean comparison angles at $p$ as the other two vertices
approach $p$ along the geodesics. We write $\angle_p(x,y)$ for the
angle between $px$ and $py$, and $\tilde\angle_p(x,y)$ for the
comparison angle. The \emph{space of directions} $\Si_p Z$ of a
CAT($\kappa$) space $Z$ at $p$ is the completion of the space of
nonconstant geodesic germs at $p$ with respect to the angle metric,
identifying germs at angle zero. It is a CAT(1) space
\cite[Section~2.1.3]{KL}. We denote the initial direction of $px$
by $\log_p x$.

By $\dim Z$ we mean the geometric dimension of Kleiner
\cite[Theorem~A]{Kleiner}. It agrees with the supremum of the
topological dimensions of compact subsets of $Z$ and satisfies
\[
           \dim Z=\sup_{p\in Z}\bigl(1+\dim\Si_p Z\bigr)
                  \qquad(Z\ne\varnothing),
\]
where $\dim\varnothing=-1$.

\subsection{Spherical geometry}\label{sec:spherical-geometry}
When working in a CAT(1) space $Z$ we write $|x,y|$ for the
distance truncated at $\pi$ and $|x,A|$ for the corresponding
distance to a set. We call $x,y$ \emph{antipodal} if
$|x,y|=\pi$. We denote the set of antipodes of $x$ by $\Ant(x)$
and put $\Ant(A)=\bigcup_{a\in A}\Ant(a)$. A segment of length
less than $\pi$ is called \emph{short}. A subset is \emph{$\pi$-convex}
if it contains the short segment between any two of its
nonantipodal points.

A \emph{round $k$-sphere} is a space isometric to the unit sphere
in $\R^{k+1}$ with its spherical metric. Its intersection with
a linear subspace is a \emph{great subsphere}. A closed half-space
through the origin cuts out a \emph{round hemisphere}.
Points of a round sphere \emph{generate} it if they do not lie in
a proper great subsphere. In a specified round sphere $\si$ we
denote the antipode of $a$ by $-a$ and put $-A=\{-a:a\in A\}$
for $A\subset\si$. We write $\hat a$ for an arbitrary antipode
of $a$ in $Z$.

We denote the Euclidean scalar product by $\ip{\cdot}{\cdot}$,
the linear span and the Euclidean convex hull by $\spn$ and
$\conv$, respectively. For points of the unit sphere, $|x-y|$
denotes the Euclidean distance. For a linear subspace $V$ we write
$\pr_V$ for orthogonal projection onto $V$ and $V^\perp$ for its
orthogonal complement. For a linear map, $\|\cdot\|$ denotes
the operator norm. We identify the space
of directions of a round sphere at $p$ with its unit tangent sphere
at $p$. In particular, $\log_p x$ denotes a unit vector.

A round sphere $\si\subset Z$ is called
\emph{full-dimensional} if its dimension equals $\dim Z$.
In this case, if $\dim Z>0$, then $\Si_p\si$ is full-dimensional
in $\Si_p Z$ for every $p\in\si$ by the dimension formula above.

Let $\si\subset Z$ be a full-dimensional round sphere and $z\in Z$.
Then $\si$ contains an antipode of $z$. More precisely, for
$p\in\si$ with $0<|z,p|<\pi$ the segment $zp$ extends beyond $p$
along $\si$ to a geodesic of length $\pi$
\cite[Lemma~3.1]{BL}. Putting
$D_\si(z)=-(\Ant(z)\cap\si)$, we obtain
\begin{equation}\label{eq:antipode}
    |z,p|=\pi-|p,\Ant(z)\cap\si|
         =\max_{a\in D_\si(z)}|p,a|
                    \qquad(p\in\si).
\end{equation}
In particular, if $z$ has a unique antipode in $\si$, then $z\in\si$.

For CAT(1) spaces $Z_1,Z_2$ we denote their \emph{spherical join}
by $Z_1\circ Z_2$. It is the unit sphere about the vertex in the
product of the Euclidean cones over $Z_1$ and $Z_2$, endowed with
the angle metric at the vertex \cite[Sections~2.1--2.2]{KL}.
The empty set is regarded as the round sphere of dimension $-1$,
and a join with this factor is identified with the other factor.
The Euclidean cone over $Z$ consists of points $tx$, $x\in Z$,
$t\geq0$, with all $0x$ identified and
$|tx,sy|^2=t^2+s^2-2ts\cos|x,y|$.
If $Z_1,Z_2$ are closed $\pi$-convex subsets of $Z$ and
$|z_1,z_2|=\pi/2$ for all $z_i\in Z_i$, then the segments $z_1z_2$
form an isometrically embedded copy of $Z_1\circ Z_2$
\cite[Sections~2.2.2 and~2.3.3]{KL}.

A spherical suspension is a spherical join with a round $0$-sphere.
We use the following form of the Lune Lemma
\cite[Lemma~2.5]{BB99}. The union of the
geodesics of length $\pi$ joining antipodes $p,\hat p$, if any,
is the spherical suspension
\[
       \{p,\hat p\}\circ
       \{z\in Z:|p,z|=|\hat p,z|=\pi/2\}.
\]
In particular, the angle between any two such geodesics at either
endpoint equals the distance between their midpoints.

\begin{lem}\label{lem:sphere_extension}
Let $\si\subset Z$ be a round sphere of positive dimension,
$p\in\si$ and $\hat p\in\Ant(p)$. Suppose that for some
$0<t<\pi/2$ we have
\[
       |\hat p,z|=\pi-t\qquad(z\in\si,\ |p,z|=t).
\]
Then there exists a round sphere $\si'$ of the same dimension
containing $p,\hat p$ with
\[
               \ol B_t(p)\cap\si'=\ol B_t(p)\cap\si .
\]
\end{lem}
\begin{proof}
For each such $z$ the concatenation $pz\hat p$ is a geodesic of
length $\pi$. By the Lune Lemma, sending its initial direction to
its midpoint embeds $\Si_p\si$ isometrically into the equator of
the suspension. Suspending the image gives $\si'$.
\end{proof}

\subsection{Hadamard spaces and their ideal boundaries}\label{sec:ideal-boundary}
We use the usual metric product, with squared distance equal to
the sum of squared distances in the factors.
A \emph{Hadamard space} is a locally compact, geodesically complete
CAT(0) space $X$. Thus $X$ is proper, i.e.\ closed bounded sets are
compact \cite[Proposition~I.3.7]{BH}. Since local geodesics in $X$
are geodesics \cite[Proposition~II.1.4]{BH}, every nonconstant
segment extends to a line. By properness the same holds for rays. We say
that $X$ is \emph{irreducible} if it does not split as a metric
product of two spaces containing more than one point.

We recall the following facts from \cite[Chapters~II.2, II.8 and II.9]{BH}
and \cite[Section~2.3]{KL}. The distance between two geodesics
parametrized proportionally to arc length on the same interval is
convex. A subset of $X$ is \emph{convex} if it contains the segment
between any two of its points. For a nonempty closed convex subset
$Y\subset X$, the function
$|\cdot,Y|$ is convex and nearest point projection $\pi_Y:X\to Y$
is $1$-Lipschitz.

Rays are \emph{asymptotic} if they have finite Hausdorff distance.
The \emph{ideal boundary} $\geo X$ consists of the asymptote classes
of rays. The endpoints $c(\pm\infty)$ of a line $c$ are represented
by the rays $t\mapsto c(\pm t)$, $t\geq0$. For $x\in X$ and
$\xi\in\geo X$ we denote the unique ray
from $x$ representing $\xi$ by $x\xi$. In particular,
\begin{equation}\label{eq:asymptotic}
          |(x\xi)(t),(y\xi)(t)|\leq |x,y|\qquad(t\geq0).
\end{equation}
The cone topology on $\geo X$ is given by locally uniform convergence
of rays starting at a fixed point $o\in X$. A sequence $x_i\in X$
converges to $\xi\in\geo X$ if $|o,x_i|\to\infty$ and the segments
$ox_i$ converge locally uniformly to $o\xi$. These notions are
independent of $o$ and $X\cup\geo X$ is compact and metrizable.
We identify $\geo Y$ with the subset of $\geo X$ represented by
rays in $Y$.

We denote by $\angle_x(\xi,\eta)$ the angle between $x\xi$ and
$x\eta$. The \emph{Tits angle} is given by
\[
  \angle_T(\xi,\eta)=\sup_{x\in X}\angle_x(\xi,\eta)
     =\lim_{s,t\to\infty}\tilde\angle_o((o\xi)(s),(o\eta)(t)).
\]
It is lower semicontinuous in the cone topology. The associated
length metric $|\cdot,\cdot|_T$ (the infimum of lengths of paths
for the angular metric) is the \emph{Tits metric}, possibly
taking the value $\infty$. The \emph{Tits boundary} $\tits X$ is
the ideal boundary equipped with this metric. It is CAT(1) (with
extended distances allowed) and
\[
      \angle_T(\xi,\eta)=\min\{\pi,|\xi,\eta|_T\}.
\]
Thus in \eqref{eq:antipode} the distance on $\tits X$ is the Tits
angle. In particular, $\Ant(\xi)=\{\eta:|\xi,\eta|_T\geq\pi\}$.
Balls at infinity are Tits balls and $|\xi,A|_T$ denotes the
infimum of $|\xi,a|_T$ over $a\in A$. For Hausdorff distances at
infinity we use the Tits angle, so that
\[
    |\xi,A|_H=\sup_{a\in A}\angle_T(\xi,a),\qquad
    \angle_T(\xi,A)=\inf_{a\in A}\angle_T(\xi,a).
\]
We call two ideal points \emph{opposite} if they are the endpoints
of a line. Opposite points are antipodal.

For any $o\in X$ the map from the Euclidean cone
over $\tits X$ to $X$ sending $t\xi$ to $(o\xi)(t)$ is $1$-Lipschitz
\cite[Section~2.3.2]{KL}.

The \emph{Busemann function} centered at $\xi$ and based at $o$ is
\[
       b_{\xi,o}(x)=\lim_{t\to\infty}\bigl(|x,(o\xi)(t)|-t\bigr).
\]
It is convex, $1$-Lipschitz and satisfies
$b_{\xi,o}(x)-b_{\xi,o}(y)=b_{\xi,y}(x)$. It depends continuously
on $(\xi,o)$ in the topology of locally uniform convergence
\cite[Theorem~II.8.13]{BH}. The comparison angle formula above
and the Euclidean law of cosines give its asymptotic slope along
a ray,
\begin{equation}\label{eq:slope}
       \lim_{t\to\infty}\frac{b_{\xi,o}((o\eta)(t))}{t}
                             =-\cos\angle_T(\xi,\eta).
\end{equation}

\subsection{Flats and parallel sets}\label{sec:parallel-sets}
An \emph{$m$-flat} is the image of an isometric embedding of $\R^m$.
A line has \emph{rank one} if it does not bound a flat half-plane,
i.e.\ an isometrically embedded Euclidean half-plane. We say that
a Hadamard space has \emph{higher rank} if every line bounds a flat
half-plane. Two flats are
\emph{parallel} if they have finite Hausdorff distance, equivalently,
if they have the same ideal boundary. The \emph{parallel set} $P(F)$
of a flat $F$ is the union of all flats parallel to $F$. It is closed,
convex and splits isometrically as
\[
                       P(F)=F\times Y
\]
with the parallel flats as slices $F\times\{y\}$, $y\in Y$, and
$Y$ called the cross section \cite[Section~2.3.3]{KL}.
In particular, distinct parallel lines bound a flat strip, i.e.\
an isometric copy of $\R\times[0,a]$ with $a>0$
\cite[Lemma~2.3.5]{KL}.
For a line $c$ with endpoints $\xi,\hat\xi$ we also write
$P(c)=P(\xi,\hat\xi)$. In the Tits angle metric the ideal boundary of
$P(c)$ is the spherical suspension of the ideal boundary of the
cross section $Y$, with poles $\xi,\hat\xi$
\cite[Section~2.3.3, (11)]{KL}. If $Y$ is bounded, this boundary consists
of the two poles.

A group of isometries acts \emph{cocompactly} on $X$ if some compact
subset meets every orbit. We call $X$ \emph{cocompact} if $\Isom(X)$
acts cocompactly. For a cocompact Hadamard space,
put
\[
                         n=\dim\tits X+1.
\]
By Kleiner's theorem \cite[Theorem~C]{Kleiner}, $n$ is finite and
equals the largest dimension of a flat in $X$. For $m\geq2$ the
Tits boundary of an $m$-flat is a round $(m-1)$-sphere
\cite[Section~2.3]{KL}. For $n\geq2$ we call round $(n-1)$-spheres
in $\tits X$ \emph{top-dimensional}. Every such sphere bounds an
$n$-flat by \cite[Proposition~2.1]{Leeb}, since it cannot bound
a round $n$-hemisphere.

For fixed $R,\eps>0$ the cardinality of an $\eps$-separated
subset of a ball of radius $R$ in $X$ is uniformly bounded,
by properness and cocompactness. Moreover, there exists
$\Lambda<\infty$ such that for every $n$-flat $F$ we have
\begin{equation}\label{eq:width}
                |x,F|\leq\Lambda\qquad(x\in P(F)).
\end{equation}
Otherwise the splitting of $P(F)$ would
give arbitrarily wide strips $\R^n\times[-i,i]$. Moving the
origins into a fixed compact set and applying Arzel\`a--Ascoli
would yield an $(n+1)$-flat.

If $\xi_i\to\xi$ in $\geo X$, then every line ending at $\xi$ is a
locally uniform limit of lines ending at $\xi_i$, after passage to
a subsequence
\cite[Lemma~17]{OR}.

\begin{lem}\label{lem:escaping}
Let $F_i$ be flats with $|o,F_i|\to\infty$ and suppose that
$\pi_{F_i}(o)\to w\in\geo X$. If $\xi_i\in\geo F_i$ converge
to $\xi\in\geo X$, then $\angle_T(w,\xi)\leq\pi/2$. In particular,
the set of such limits cannot contain a top-dimensional round sphere.
\end{lem}
\begin{proof}
Put $x_i=\pi_{F_i}(o)$. Projecting to $F_i$ gives
$|o,(x_i\xi_i)(t)|\geq t$, hence $b_{\xi_i,o}(x_i)\leq0$.
By convexity, $b_{\xi_i,o}$ is nonpositive on $ox_i$. Passing
to the limit, $b_{\xi,o}$ is nonpositive on $ow$. Now apply
\eqref{eq:slope}. The last assertion follows since every
top-dimensional round sphere contains an antipode of $w$.
\end{proof}

\subsection{Dynamics at infinity}\label{sec:dynamics}
Let $\Ga\leq\Isom(X)$ be a group of isometries of a Hadamard space.
We refer to \cite[Chapter~III]{Ballmann}, \cite{GS} and
\cite[Section~3]{dynamics} for background. The group $\Ga$ acts
on $\geo X$ by homeomorphisms and on $\tits X$ by isometries.
A discrete group acts \emph{geometrically} on $X$ if it acts
isometrically, cocompactly and properly discontinuously. The last
condition means that for every compact $C\subset X$ only finitely
many group elements $\ga$ satisfy $\ga C\cap C\ne\varnothing$.
In particular, the image of the group is closed in $\Isom(X)$
since for each $R>0$ only finitely many elements move $o$ by at most $R$.

A line $c$ is \emph{$\Ga$-periodic} if $\ga c(t)=c(t+s)$ for some
$\ga\in\Ga$, $s>0$ and all $t\in\R$. It is \emph{$\Ga$-recurrent}
if there exist $t_i\to\infty$ and $\ga_i\in\Ga$ such that
$\ga_i c(t_i+\cdot)\to c$ locally uniformly.

Unless specified otherwise, closures at infinity are taken in the
cone topology. We put $M_\xi=\ol{\Ga\xi}$. A \emph{minimal set}
is a nonempty closed $\Ga$-invariant subset of $\geo X$ on which
every orbit is dense. A point $\xi$ is \emph{minimal} if $M_\xi$
is a minimal set. The action on $\geo X$ is \emph{minimal} if
every orbit is dense in $\geo X$. A subset of $\geo X$ is
\emph{symmetric} if
every line with one endpoint in the subset has both endpoints in it.

Two points $\xi,\eta\in\geo X$ are \emph{$\Ga$-dual} if there
exist $\ga_i\in\Ga$ with
\[
            \ga_i^{-1}o\longrightarrow\xi,\qquad
            \ga_i o\longrightarrow\eta
\]
for some, equivalently every, $o\in X$. We denote by $\Dual(\xi)$
the set of points $\Ga$-dual to $\xi$. The group $\Ga$ satisfies
the \emph{duality condition} of Chen and Eberlein \cite{CE} if the
endpoints of every line are $\Ga$-dual. In this case every point of
$\geo X$ is minimal by \cite[Proposition~III.1.9]{Ballmann}.

Duality is symmetric and closed, the latter by a diagonal argument.
Replacing $\ga_i$ by $g\ga_i h^{-1}$ for $g,h\in\Ga$ shows that
it is invariant in each variable separately. Thus $\Dual(\xi)$ is
closed and invariant, and is constant as $\xi$ varies in a minimal
set. If $\Ga$ acts cocompactly on $X$, every $\Dual(\xi)$ is nonempty.
In fact, choose $\ga_i^{-1}o$ at bounded distance from $(o\xi)(i)$
and pass to a subsequence so that $\ga_i o$ converges.

\subsection{Limit operators}\label{sec:limit-operators}
Following Guralnik--Swenson \cite{GS}, we call the elements of
the pointwise closure
\[
             \EE=\ol{\Ga}\subset(\geo X)^{\geo X}
\]
\emph{limit operators}. Here we take the product of the cone
topologies. By Tychonoff's theorem, $\EE$ is compact. We use pointwise cluster points in this
compact space; it need not be metrizable, even for discrete $\Ga$.
In particular,
$\EE\xi=M_\xi$ for every $\xi$. Moreover, $\EE$ is a semigroup
under composition. Indeed,
for $S,T\in\EE$ we have $\ga T\in\EE$ for every $\ga\in\Ga$ by
continuity of $\ga$, and hence $ST\in\EE$ by approximation of $S$.
By lower semicontinuity of the Tits angle, every limit operator
is $1$-Lipschitz for $\angle_T$.

A set is \emph{Tits compact} if it is compact in the Tits metric.
On such a set, pointwise convergence of limit operators is
uniform in the cone topology. In fact, comparison gives
\[
          |(o\xi)(t),(o\eta)(t)|\leq t\angle_T(\xi,\eta).
\]
Thus the identity from the angular metric to any compatible metric
on $\geo X$ is uniformly continuous. The assertion follows by taking
finite nets. In particular, on a Tits compact set every limit
operator is a uniform limit in the cone topology of a sequence in $\Ga$.

We use the $\pi$-convergence inequality of Papasoglu--Swenson
\cite[Lemma~19]{PS} in the formulation of \cite[Theorem~3.3]{GS};
see \cite[Section~3]{dynamics} for a short proof.

\begin{lem}[$\pi$-convergence]\label{lem:pi-convergence}
Suppose $\ga_i^{-1}o\to\xi$, $\ga_i o\to\eta$ and let $T\in\EE$
be a pointwise cluster point of $(\ga_i)$. Then
\begin{equation}\label{eq:pi-convergence}
        \angle_T(\xi,p)+\angle_T(\eta,Tp)\leq\pi
                               \qquad(p\in\geo X).
\end{equation}
In particular, $T\hat\xi=\eta$ for every $\hat\xi\in\Ant(\xi)$.
\end{lem}

For a nonempty closed invariant set $M\subset\geo X$, the function
$|\cdot,M|_H$ is lower semicontinuous and invariant. Hence it is
constant on minimal sets and nonincreasing under limit operators.
As in \cite[Corollary~16]{Ricks}, using $TM\subset M$ and taking
the supremum over $p\in M$ in \eqref{eq:pi-convergence}, we obtain
\begin{equation}\label{eq:dual}
       |\xi,M|_H+\angle_T(\eta,M)\leq\pi
                          \qquad(\eta\in\Dual(\xi)).
\end{equation}
In particular,
\begin{equation}\label{eq:max}
              |\xi,M|_H=\pi\quad\Longrightarrow\quad\Dual(\xi)\subset M .
\end{equation}

The following observation is due to Ricks
\cite[Lemmas~24 and~25]{Ricks1}, cf.\ \cite[Corollary~1.6]{BB08}.
The argument only requires that every ideal point have a dual point.

\begin{lem}\label{lem:minimal-pair}
Suppose $\Dual(\xi)\ne\varnothing$ for every $\xi\in\geo X$. Let
$M,N$ be minimal sets containing antipodes $m\in M$, $\hat m\in N$.
Then for every $p\in M$ and $q\in N$,
\[
       \Ant(p)\subset\Dual(p)=N,\qquad
       \Ant(q)\subset\Dual(q)=M.
\]
In particular $M\cup N$ is symmetric. If $M\cup N=\geo X$, then
$\Ga$ satisfies the duality condition.
\end{lem}

\subsection{Pulling}\label{sec:pulling}
Suppose $t_i\to\infty$ and $\ga_i\in\Ga$ satisfy
\begin{equation}\label{eq:pulling-sequence}
            \ga_i(o\xi)(t_i+\cdot)\longrightarrow c
\end{equation}
locally uniformly for some line $c$. We say that $(\ga_i)$
\emph{pulls from} $\xi$. Then $\ga_i^{-1}o\to\xi$ and
$\ga_i o\to c(-\infty)$, since $\ga_i(o\xi)(t_i)$ stays bounded
and the segments back to $\ga_i o$ converge to the negative ray
of $c$. If $\Ga$ acts cocompactly on $X$, we can pull from any
ideal point by moving $(o\xi)(i)$ into a fixed compact set and
passing to a subsequence.

The next lemma combines the pulling argument of Guralnik--Swenson
\cite[Lemmas~3.17 and~3.19]{GS}, cf.\ \cite[Proposition~19]{Ricks1},
with the construction in \cite[proof of Lemma~5]{OR}.

\begin{lem}\label{lem:pulling}
Suppose \eqref{eq:pulling-sequence} holds and let $T$ be a
pointwise cluster point of $(\ga_i)$ on $\geo X$. Put
$\eta=c(-\infty)$. Then $T\xi=c(+\infty)$ and
\begin{equation}\label{eq:pull}
        \angle_T(T\xi,Tp)=\angle_T(\xi,p)
                         =\pi-\angle_T(\eta,Tp)
                         \qquad(p\in\geo X).
\end{equation}
Moreover, there exists a $1$-Lipschitz map $Q:X\to P(c)$ with
$Q(o)=c(0)$ having the following property. For each line $d$ with
endpoint $\xi$, the restriction of $Q$ to $P(d)$ is an isometric
embedding inducing $T$ on $\geo P(d)$. In particular, $T$ is
isometric for the Tits angle on the ideal boundary of every flat
with $\xi$ at infinity.
\end{lem}
\begin{proof}
Consider the maps
\[
       C_i(x,s)=\ga_i(x\xi)(\max\{t_i+s,0\}),\qquad (x,s)\in X\times\R .
\]
They are $1$-Lipschitz in each variable, and the points $C_i(o,0)$
stay in a compact set. By Arzel\`a--Ascoli and properness, their closure
in the topology of locally uniform convergence is compact. Since $T$
is a pointwise cluster point of $(\ga_i)$, compactness of this closure
gives a joint cluster point $(T,C)$ of $(\ga_i,C_i)$ in the
product of these compact spaces. For $x\in X$, the curve
$c_x(s)=C(x,s)$ is a line since $t_i\to\infty$. By \eqref{eq:asymptotic},
$|c_x(s),c(s)|\leq |x,o|$ for all $s\in\R$. Thus the lines $c_x$
are parallel to $c$ and $Q(x)=c_x(0)$ defines a $1$-Lipschitz map
into $P(c)$.

On $P(d)$ the maps $x\mapsto(x\xi)(t_i)$ are translations in the
line factor. Hence $Q|_{P(d)}$ is isometric. These translations
fix $\geo P(d)$ pointwise. The restrictions of $C_i(\cdot,0)$
to rays in $P(d)$ are therefore rays with ideal endpoints given
by $\ga_i$. The joint cluster point property and continuity of
the passage from rays to ideal endpoints show that the induced
map of $Q$ on $\geo P(d)$ agrees with $T$. Every flat with $\xi$ at
infinity lies in the parallel set of any of its lines towards $\xi$.

The positive rays in \eqref{eq:pulling-sequence} give
$T\xi=c(+\infty)$. Since $T$ is $1$-Lipschitz, \eqref{eq:pi-convergence} yields
\[
    \pi\leq\angle_T(T\xi,Tp)+\angle_T(Tp,\eta)
         \leq\angle_T(\xi,p)+\pi-\angle_T(\xi,p)=\pi .
\]
This proves \eqref{eq:pull}.
\end{proof}

\subsection{Incompressibility}\label{sec:incompressibility}
A pair $p,q\in\geo X$ is \emph{incompressible} if
$\angle_T(Tp,Tq)=\angle_T(p,q)$ for every $T\in\EE$. A set is
incompressible if all its pairs are incompressible \cite[Section~4]{GS}.
Since $\EE$ is a semigroup, limit operators take incompressible
sets to incompressible sets.

The following characterization is a variant of the criterion of
Ballmann--Buyalo \cite{BB08}, cf.\ \cite[Section~3.7]{dynamics}.

\begin{lem}\label{lem:incompressible_pair}
Suppose $\Ga$ acts cocompactly on $X$. For $p,q\in\geo X$ the
following are equivalent.
\begin{enumerate}
\item[(i)] The pair $p,q$ is incompressible.
\item[(ii)] $\angle_T(p,q)+\angle_T(q,\hat p)=\pi$ for every $\hat p\in\Ant(p)$.
\item[(iii)] $\angle_x(p,q)=\angle_T(p,q)$ for every $x\in X$.
\end{enumerate}
\end{lem}
\begin{proof}
(i)$\Rightarrow$(ii).
Pull from $\hat p$ and take $T,\eta$ as in Lemma~\ref{lem:pulling}.
Then $Tp=\eta$ and \eqref{eq:pull} gives
\[
    \angle_T(\hat p,q)=\pi-\angle_T(Tp,Tq)=\pi-\angle_T(p,q).
\]

(ii)$\Rightarrow$(iii).
Extend $xp$ backwards to a line with other endpoint $\hat p$. Then
\[
  \pi\leq\angle_x(p,q)+\angle_x(q,\hat p)
       \leq\angle_T(p,q)+\angle_T(q,\hat p)=\pi .
\]

(iii)$\Rightarrow$(i).
By comparison, for any $s,t>0$ the comparison angle at $x$
between $(xp)(s)$ and $(xq)(t)$ equals $\angle_T(p,q)$. As this
holds at every basepoint, the same equality holds for all translates
of the pair and passes to their cone limits. Thus
$\angle_T(Tp,Tq)\geq\angle_T(p,q)$ for every $T\in\EE$. The reverse
inequality follows from the $1$-Lipschitz property of limit operators.
\end{proof}

\section{Recurrent flats and minimal images}\label{sec:recurrent-flats}

Let $X$ be a Hadamard space of maximal flat dimension $n\geq2$ and
$G\leq\Isom(X)$ a closed subgroup acting cocompactly on $X$. We use
the notation of
Section~\ref{sec:preliminaries} with respect to $G$. In particular,
$\EE$ denotes the semigroup of limit operators for $G$.

We first use recurrence of parametrized $n$-flats to construct
a retraction in $\EE$ onto a top-dimensional round sphere $\Si$,
so that invariant sets at infinity can be studied through their
intersections with $\Si$. We then choose an incompressible subset
of $\Si$ meeting every minimal set; both constructions will be
used in the proofs of Theorems~\ref{thm:main} and~\ref{prop:rr-minimal}.

\subsection{Minimal flats}
Denote by $\mathcal F_n$ the space of isometric embeddings
$f:\R^n\to X$ modulo postcomposition by $G$, endowed with the
quotient topology of locally uniform convergence. The group $\R^n$
acts on $\mathcal F_n$ by translations in the domain,
\[
                 \tau_v[f]=[f(v+\cdot)] .
\]
When there is no danger of confusion, we denote an embedding and
its class by the same letter.

The space $\mathcal F_n$ is compact and metrizable. In fact, a
$G$-invariant metric on the space of embeddings is given by
\[
  d(f,h)=\sum_{j=1}^\infty 2^{-j}
            \min\bigl\{1,\sup_{|v|\leq j}|f(v),h(v)|\bigr\}.
\]
The action of $\Isom(X)$ on $X$ is proper for the compact-open
topology. Indeed, any sequence of isometries taking a given point
into a bounded set subconverges locally uniformly to an isometry,
by Arzel\`a--Ascoli applied to the maps and their inverses. Since
$G$ is closed, the orbits of embeddings are closed. Thus
$\inf_{g\in G}d(f,gh)$ defines a metric on the quotient and
convergent classes admit convergent representatives. Moving the
origins into a fixed compact set and applying Arzel\`a--Ascoli
once more gives compactness. This compactness argument uses only
properness and cocompactness and also applies to a proper CAT(0)
space with an $n$-flat, without geodesic completeness.

We call $f$ a \emph{minimal parametrized flat} if the closure
$\mathcal F$ of its translation orbit in $\mathcal F_n$ is minimal,
i.e.\ every translation orbit in $\mathcal F$ is dense.
An $n$-flat is called \emph{minimal} if it admits such a
parametrization. Compactness and Zorn's lemma give a minimal
nonempty closed translation-invariant subset of $\mathcal F_n$.
Each of its elements is a minimal parametrized flat.

Let $f$ be minimal. For each neighborhood $U$ of $[f]$ in
$\mathcal F$ the return vectors
\[
                   \{v\in\R^n:\tau_v[f]\in U\}
\]
are relatively dense in $\R^n$, i.e.\ every ball of some fixed
radius contains a return vector. This follows since finitely many
translates of $U$ cover $\mathcal F$. In particular, $f$ is
\emph{recurrent}, i.e.\ $\tau_{v_i}[f]\to[f]$ for some sequence
with $|v_i|\to\infty$.

\subsection{A retraction onto a round sphere}
By a \emph{retraction} onto $A\subset\geo X$ we mean a map
$\geo X\to A$ fixing $A$ pointwise. We do not require continuity
in the cone topology. The following is a version of the folding lemma of
Guralnik--Swenson \cite[Theorem~3.25]{GS} for minimal flats.

\begin{lem}\label{lem:recurrent-sphere}
Let $F$ be a minimal $n$-flat and $\Si=\tits F$. Then
$-u\in\Dual(u)$ for every $u\in\Si$, and there exists a retraction
$\rho_\Si\in\EE$ onto $\Si$.
\end{lem}
\begin{proof}
Choose a minimal parametrization $f:\R^n\to F$ and put $o=f(0)$.
Let $u\in\Si$ and let $w$ be the unit vector with
$f(tw)\to u$ as $t\to\infty$. By relative density of the return
vectors, we may choose $v_i\in\R^n$ and $g_i\in G$ with
\[
 |v_i|\to\infty,\qquad v_i/|v_i|\to w,\qquad
 f_i=g_if(v_i+\cdot)\longrightarrow f
\]
locally uniformly. Indeed, for a decreasing neighborhood basis at
$[f]$ choose the $i$-th return vector within the corresponding
return radius $R_i$ of $t_iw$, where $t_i>i(1+R_i)$.
Thus we need neither recurrence of a prescribed line nor a periodic flat.

Since $|g_i^{-1}o,f(v_i)|=|o,f_i(0)|\to0$, we have $g_i^{-1}o\to u$.
On the other hand, $g_i o=f_i(-v_i)\to-u$, as is seen by taking
the limit of the segments from $f_i(0)$ to $f_i(-v_i)$.
Thus $-u\in\Dual(u)$. The convergence $f_i\to f$ also shows that
any pointwise cluster point $T_u$ of $(g_i)$ on $\geo X$ fixes
$\Si$ pointwise.

By the $1$-Lipschitz property of $T_u$ and $\pi$-convergence, for $z\in\geo X$,
\[
  \pi\leq\angle_T(u,T_uz)+\angle_T(-u,T_uz)
      \leq\angle_T(u,z)+\pi-\angle_T(u,z)=\pi .
\]
Since limit operators are $1$-Lipschitz, equality in the triangle
inequality is preserved when we apply any limit operator fixing
$\Si$ pointwise to $T_uz$.
Choose $u_1,\ldots,u_n$ generating
$\Si$ and put $\rho_\Si=T_{u_n}\cdots T_{u_1}$.
For every point $z'$ in its image we have
\[
           \angle_T(u_j,z')+\angle_T(-u_j,z')=\pi
                           \qquad(1\leq j\leq n).
\]
By \eqref{eq:antipode}, the minimum and maximum of $|u_j,a|_T$
over $a\in\Ant(z')\cap\Si$ agree for each $j$. Since distances to
the $u_j$ determine a point of $\Si$, the point $z'$ has a unique
antipode in $\Si$. Hence $z'\in\Si$, as desired.
\end{proof}

Fix $F,\Si,\rho_\Si$ as in Lemma~\ref{lem:recurrent-sphere}.
For any nonempty closed $G$-invariant subset $M\subset\geo X$ we
call $M\cap\Si$ its \emph{trace} on $\Si$.

\begin{cor}\label{cor:trace}
For every such $M$ we have $\rho_\Si M=M\cap\Si$ and
\begin{equation}\label{eq:trace}
     |u,M|_H=\max_{a\in M\cap\Si}|u,a|_T
            =\pi-\angle_T(-u,M)\qquad(u\in\Si).
\end{equation}
Moreover, $\Ant(M)\cap\Si=-(M\cap\Si)$.
\end{cor}
\begin{proof}
The first assertion follows since $\rho_\Si$ preserves $M$ and
fixes $\Si$. Its $1$-Lipschitz property gives
$\angle_T(-u,M)=|-u,M\cap\Si|_T$. By \eqref{eq:dual}, applied
to $u,-u$, we have (cf.\ \cite[Lemma~18]{Ricks})
\[
 \max_{a\in M\cap\Si}|u,a|_T\leq |u,M|_H
       \leq\pi-\angle_T(-u,M)=\max_{a\in M\cap\Si}|u,a|_T .
\]
Thus $u\in\Ant(M)\cap\Si$ implies $-u\in M\cap\Si$.
The reverse inclusion is clear.
\end{proof}

\subsection{Incompressible images}
We pass to an inclusion-minimal image of $\Si$ under limit operators
mapping $\Si$ into itself, cf.\ \cite[Sections~4--5]{GS}.

\begin{lem}\label{lem:minimal-image}
There exists a retraction $\rho_K\in\EE$ onto a compact
$\pi$-convex incompressible subset $K\subset\Si$ such that
\[
                 J=\{(\rho_K T)|_K:T\in\EE\}
\]
is a compact group of isometries of $K$. Every point of $K$
is minimal and every minimal set meets $K$. For $x\in K$,
\begin{equation}\label{eq:chart}
    \rho_K M_x=M_x\cap K=Jx,\qquad
    M_x\cap\Si=\{Tx:T\in\EE,\ TK\subset\Si\}.
\end{equation}
\end{lem}
\begin{proof}
The restrictions to $\Si$ of limit operators mapping $\Si$ into
itself form a compact semigroup. In fact, $\Si$ is compact in
the Tits metric, hence closed in the cone topology, and on $\Si$
the two topologies agree. In particular, the restrictions form
a compact set in the topology of uniform convergence.
Choose an inclusion-minimal image
$K=S\Si\subset\Si$. Such an image exists by compactness, since
for every closed $A\subset\Si$ the condition $T\Si\subset A$
is closed and every decreasing chain of images thus has a lower
bound and Zorn's lemma applies.

We recall that a surjective $1$-Lipschitz self-map $h$ of a compact
metric space is an isometry. By Arzel\`a--Ascoli a subsequence
$h^{k_i}$ converges uniformly. Since $h^{k_i}$ is surjective,
$h^{k_{i+1}-k_i}$ converges uniformly to the identity.
Thus no distance can decrease.

By minimality $SK=K$. Hence $S\rho_\Si$ maps $\geo X$ onto $K$
and restricts to an isometry of $K$. Taking a cluster point of
positive powers whose restrictions to $K$ converge to the identity
gives a retraction $\rho_K\in\EE$. It fixes every short segment
with endpoints in $K$ since it is $1$-Lipschitz and short
segments are unique. Thus $K$ is $\pi$-convex.

For any $T\in\EE$, minimality applied to $\rho_K T\rho_K$ gives
$\rho_K TK=K$. Hence $(\rho_K T)|_K$ is an isometry of $K$ and
\[
       |x,y|_T=|\rho_K Tx,\rho_K Ty|_T
               \leq\angle_T(Tx,Ty)\leq |x,y|_T\qquad(x,y\in K).
\]
In particular $K$ is incompressible. The elements of $J$ are
precisely the restrictions to $K$ of limit operators $T$ with
$TK\subset K$. This condition is closed in $\EE$, so $J$ is compact
in the topology of uniform convergence on $K$. It is closed under
composition, and the argument with powers gives the inverses.

For $x\in K$ and $T\in\EE$ we can therefore send $Tx$ back to $x$
by first applying $\rho_K$ and then a limit operator inducing
the inverse of $(\rho_K T)|_K$. Thus $M_{Tx}=M_x$ and $x$ is
minimal. Every minimal set meets $K$ since it is preserved by
$\rho_K$. Finally, \eqref{eq:chart} follows from $M_x=\EE x$
by applying $\rho_K$ and $\rho_\Si$, respectively.
\end{proof}

Denote by $K^J=\{x\in K:Jx=\{x\}\}$ the fixed point set of $J$.
Suppose that $K$ contains no antipodal pair. Then $K$ lies in an
open hemisphere. Indeed, otherwise $0\in\conv K$ by separation. In a convex
representation of $0$ with the fewest terms, moving one term to
the other side and normalizing gives an antipodal pair in $K$
by $\pi$-convexity.

Each element of $J$ extends uniquely to an
orthogonal map of $\spn K$, since it preserves scalar products.
Thus for $y\in K$ the point $v$ of least norm in $\conv(Jy)$ is
nonzero and fixed by $J$. By $\pi$-convexity, $v/|v|\in K$. Thus, if $K$ contains no antipodal pair, $K^J\ne\varnothing$.

\subsection{Simultaneous collapse}
By \eqref{eq:chart}, a minimal set $M$ satisfies $\rho_K M=\{x\}$
if and only if $M=M_x$ and $x\in K^J$. In particular, the following
lemma applies to $M=\geo X$ if the action at infinity is minimal
and $K$ consists of a single point.

\begin{lem}\label{lem:simultaneous-collapse}
Let $M$ be a minimal set with $\rho_K M=\{x\}$. For every Tits
compact subset $A\subset M$ and every $m\in M$ there exist $g_i\in G$
such that both $g_i|_A$ and $g_i^{-1}|_A$ converge uniformly to $m$
in the cone topology.
\end{lem}
\begin{proof}
Let $U$ be a relatively open neighborhood of $m$ in $M$.
Choose $h\in G$ with $hx\in U$. Approximating $h\rho_K$ on
a Tits compact subset of $M$ shows that this subset can be
mapped into $U$ by an element of $G$.

For $T\in\EE$, the set $TA\subset M$ is Tits compact since $T$ is
$1$-Lipschitz. Thus the sets
\[
             \{T\in\EE:\delta TA\subset U\},\qquad \delta\in G,
\]
cover $\EE$. They are open by uniform convergence on $A$ in the
cone topology. Choose a finite subcover given by
$\delta_1,\ldots,\delta_k$ and take $g\in G$ mapping
$\bigcup_{j=1}^k\delta_j^{-1}A$ into $U$. For some $j$ we have
$\delta_jg^{-1}A\subset U$. Hence both $g\delta_j^{-1}$ and its
inverse map $A$ into $U$. Taking a decreasing neighborhood basis
at $m$ proves the assertion.
\end{proof}

\section{Spherical rigidity}\label{sec:spherical}

We prove the spherical rigidity result needed in
Section~\ref{sec:finite-trace}. We work entirely in CAT(1) spaces,
with the notation of Section~\ref{sec:spherical-geometry}.

\subsection{Pointwise extremal sets}\label{sec:pointwise}

Let $\sigma$ be the unit sphere in $\R^n$. We call a nonempty subset
$D\subset\sigma$ of spherical diameter $\theta\in(0,\pi)$
\emph{pointwise extremal} if
\begin{equation}\label{balance}
  (\cos\theta)D\subset\conv D,
\end{equation}
where $\conv$ denotes the Euclidean convex hull. For finite sets, Katz
\cite[p.~117]{Ka89} introduced and studied this condition in a slightly
different form.
The structure of pointwise extremal sets can be very complicated; besides the examples in \cite{Ka89},  Veronese embeddings of projective planes  can be seen to be pointwise extremal.

   For our
application to CAT(1) spaces, we need a criterion for such a set to be
discrete.

Write $|w,a|$ for the spherical distance and $|w-a|$ for the Euclidean
distance. For $w\in D$ we call the points of
\begin{equation}\label{contactset}
  C(w)=\{a\in D:|w,a|=\theta\}
      =\{a\in D:\ip{w}{a}=\cos\theta\}
\end{equation}
the \emph{contacts} of $w$. Suppose that $D$ is pointwise extremal.
By \eqref{balance} we can write $w\cos\theta$ as a convex combination
of points of $D$. Taking the scalar product with $w$ gives $\cos\theta$.
Since $\ip{w}{x}\ge\cos\theta$ for every $x\in D$, only contacts of $w$
can occur with positive coefficients. Thus
\begin{equation}\label{contacts}
  w\cos\theta\in\conv C(w)\qquad(w\in D).
\end{equation}

As usual, $C^{1,1}$ means continuously differentiable with locally
Lipschitz differential. Tangent spaces of submanifolds of a unit
sphere are viewed as linear subspaces of the ambient Euclidean space.

\begin{prop}\label{criterion}
Let $D\subset\sigma$ be a nonempty compact $C^{1,1}$ submanifold without
boundary, with spherical diameter $\theta\in(\pi/2,\pi)$. Suppose that
$D$ is pointwise extremal and that
\[
  T_aD=T_wD\qquad\text{for all }w\in D\text{ and }a\in C(w),
\]
where the tangent spaces are viewed as linear subspaces of $\R^n$.
Then $D$ is finite.
\end{prop}

\begin{proof}
Suppose $k=\dim D>0$. Consider the Gauss map $P(x)=\pr_{T_xD}$ with
values in the Euclidean space of symmetric matrices. It is Lipschitz
since $D$ is compact and $C^{1,1}$. Since $P(x)x=0$ and short chords
of $D$ are asymptotically tangent to $D$, we have
\[
 \|P(x)-P(y)\|\ge |P(x)(y-x)|=(1+o(1))|y-x|
 \qquad (|x-y|\to0).
\]
Thus $P$ is locally bilipschitz. In particular, its fibers are finite,
$0<\mathcal H^k(P(D))<\infty$, and its $k$-dimensional Jacobian $J_P$
is positive wherever $P$ is differentiable.

Cover $D$ by finitely many coordinate balls $U_i$ on which $P$ is
bilipschitz. By the parametric description and locality of approximate
tangent spaces \cite[Proposition~2.88 and Remark~2.87]{AFP00}, for
$\mathcal H^k$-almost every $Q\in P(D)$ we have
\[
 d_pP(T_pD)=\operatorname{Tan}^k(P(U_i),Q)
           =\operatorname{Tan}^k(P(D),Q)
 \qquad(p\in U_i\cap P^{-1}(Q)).
\]
By Rademacher's theorem \cite[Section~3.1]{EG15}, $D$ is twice
differentiable outside an $\mathcal H^k$-null set $N$
(see also \cite[Sections~2.1 and~4.2]{LW24}). Since $P$ is Lipschitz,
$P(N)$ is also null. Fix such a $Q$ outside $P(N)$ and choose $a$
maximizing $J_P$ on $P^{-1}(Q)$.

\filbreak
Let $p\in D\setminus N$, $\eta\perp T_pD$ and $X,Y\in T_pD$. The
Euclidean second fundamental form $\mathrm{II}_p$ and the corresponding
shape operator $A_{p,\eta}$ satisfy
\begin{equation}\label{shape}
 \ip{\mathrm{II}_p(X,Y)}{\eta}=\ip{A_{p,\eta}X}{Y},
 \qquad A_{p,\eta}X=(d_pP(X))\eta.
\end{equation}
Indeed, $A_{p,\eta}$ is the Hessian at $p$ of the height function
$h_\eta(x)=\ip{x}{\eta}$ on $D$, whose gradient $P(x)\eta$ vanishes
at $p$. Differentiating $P(x)x=0$ gives $A_{p,p}=-\id$.

Let $w\in C(a)$. By hypothesis, $T_wD=T_aD$, so $P(w)=Q$ and
$w\perp T_aD$. Since $h_w(x)\ge\cos\theta=h_w(a)$ for all $x\in D$,
$A_{a,w}$ is positive semidefinite. Since $d_aP$ and $d_wP$ have the same image,
for every $X\in T_aD$ there exists $Y\in T_wD$ with
\[
 d_aP(X)=d_wP(Y).
\]
Evaluating both sides at $w$ and using \eqref{shape} yields
$A_{a,w}X=A_{w,w}Y=-Y$.
Hence
\begin{equation}\label{jacobian}
 d_aP=-d_wP\circ A_{a,w},\qquad
 \det A_{a,w}=\frac{J_P(a)}{J_P(w)}\ge1.
\end{equation}

By \eqref{jacobian} and the arithmetic-geometric mean inequality,
$\operatorname{tr}A_{a,w}\ge k$ for every $w\in C(a)$. On the other hand,
by \eqref{contacts} and linearity in the normal vector,
\[
 -\cos\theta\,\id=\cos\theta\, A_{a,a}\in\conv\{A_{a,w}:w\in C(a)\}.
\]
Taking traces gives $-k\cos\theta\ge k$, contradicting $\theta<\pi$.
\end{proof}

\subsection{Spherical rigidity in CAT(1) spaces}\label{sec:two-spheres}

\begin{thm}\label{thm:spherical}
Let $Z$ be a CAT(1) space of geometric dimension $n-1$ and let
$\sigma,\sigma'\subset Z$ be round $(n-1)$-spheres identified by an
isometry $z\mapsto z'$. Identify $\sigma$ with the unit sphere in $\R^n$.
Let $D\subset\sigma$ be a nonempty compact pointwise extremal set of
spherical diameter $\theta\in(\pi/2,\pi)$. Assume that for each $a\in D$
the set of antipodes of $a$ in $\sigma'$ is $(-D)'$ and the set of
antipodes of $a'$ in $\sigma$ is $-D$. Then $D$ is finite.
\end{thm}

We keep the notation and assumptions of the theorem. To apply
Proposition~\ref{criterion}, we prove the  regularity of $D$
in Subsection~\ref{sec:regularity} and the equality of tangent spaces  in Subsection~\ref{sec:tangents}.

We use the antipode formula \eqref{eq:antipode} and the Lune Lemma
from Section~\ref{sec:spherical-geometry}.

For $a,b\in D$, apply \eqref{eq:antipode} to $a$ and $b'\in\sigma'$.
Since $C(b)\ne\varnothing$ by \eqref{contacts}, the first antipode
hypothesis gives
\begin{equation}\label{distance}
  |a,b'|=\pi-\min_{p\in D}|b',(-p)'|=\max_{p\in D}|b,p|=\theta.
\end{equation}

For $p,x\in\sigma$ with $0<|p,x'|<\pi$ put
$\xi_p(x)=\log _p x' \in\Sigma_p Z$. By \eqref{distance},
$\xi_p$ is defined on $D$ for every $p\in D$.  For $a,x,y\in\sigma$, suppose that
$x'$ and $y'$ lie in the interiors of geodesics of length $\pi$ from
$p$ to $(-a)'$. Then, by the lune lemma in the form of \cite[Lemma~2.7]{CM15},
 \begin{equation}\label{angles}
	|\xi_p(x),\xi_p(y)|=\angle_{-a'}(x',y')=\angle_{-a}(x,y)=\angle_a(x,y).
\end{equation}

\subsection{Regularity}\label{sec:regularity}
For $A\subset Z$ and $p\in A\cap\sigma$ consider the Voronoi cell
\[
  V_p^\sigma A=\{z\in\sigma:|z,p|=|z,A|\}.
\]
Let $S_p^\sigma A$ be the smallest great subsphere containing
$V_p^\sigma A$. If $A\subset \sigma$ then $V_p^{\sigma}A$ is an intersection of closed
hemispheres and hence is $\pi$-convex.

The following lemma will be used for $A=B=D$ but also in one more general case.
\begin{lem}\label{supports}
 Let $A\subset Z$ and $B\subset A\cap\sigma$.
Suppose that for each $x\in A$ the set of antipodes of $x$ in
$\sigma'$ is $(-B)'$. Then
\[
  S_p^\sigma A=S_p^\sigma B\qquad\text{for every }p\in B,
\]
and the dimension of this great sphere is independent of $p$.
\end{lem}

\begin{proof}
Fix $a,p\in B$ and put $S=S_p^\sigma A$. Since $V_p^\sigma A\subset V_p^\sigma B$,
we have $S\subset S_p^\sigma B$. It suffices to show that $m:=\dim S_a^\sigma B\le\dim S$.
We may assume $m>0$.

For $-y\in V_a^\sigma B$ with $0<t=|a,-y|<\pi/2$, we apply  \eqref{eq:antipode} and deduce, for all $x\in A$,
\[
  |x,y'|=\pi-|y',(-B)'|=\pi-t.
\]
Thus $py'(-a)'$ is a geodesic of length $\pi$. Extend $y'p$ by length $t$ in
$\sigma$ in any direction antipodal to $\xi_p(y)$. The endpoint $z$
satisfies $|z,x|\ge\pi-|y',x|=t$ for all $x\in A$, so $z\in V_p^\sigma A$.
Thus every antipode of $\xi_p(y)$ in $\Sigma_p\sigma$ lies in $\Sigma_p S$.

Let $H$ be the set of directions in $\Sigma_p\sigma$ orthogonal to
$\Sigma_p S$ and put
\[
  Y=\{\eta\in\Sigma_pZ:|\eta,h|=\pi/2\text{ for all }h\in H\}.
\]
By the dimension bound, $\Sigma_p\sigma$ is
full-dimensional in $\Sigma_pZ$.  Another application of   \cite[Lemma~2.10]{CM15} implies $\xi_p(y)\in Y$.

By \eqref{angles},  $\log_a (-y) \mapsto\xi_p(y)$ gives us
a well-defined isometric embedding of the space of directions $\Sigma _a (V^{\sigma} _a B)$ into $Y$.
  Since $V_a^\sigma B$ is $\pi$-convex and
spans $S_a^\sigma B$,  we conclude $\dim Y \geq \dim \Sigma _a (V^{\sigma} _a B)= m-1$.

The space $Y$  is the
intersection of the closed $\pi/2$-balls in $\Sigma _p Z$ centered at points of $H$.
Thus $Y$ is closed and $\pi$-convex. By \cite[Lemma~2.6]{CM15}, the
spherical join $H\circ Y$ embeds isometrically in $\Sigma_pZ$, so
\[
  \dim H+1+\dim Y\le n-2=\dim H+1+\dim\Sigma_p S.
\]
Since $\Sigma_p S\subset Y$, we conclude that $\dim S=1+\dim Y\ge m$.
\end{proof}

For $p\in D$ write $V_p=V_p^\sigma D$, $S_p=S_p^\sigma D$ and let $Y_p$ be the set
$Y$ above for $S=S_p$. By Lemma~\ref{supports} with $A=B=D$, all
$S_p$ have the same dimension $q-1$.

 For $a\in D$ and a contact   $x\in C(a)$, we have
$-x\in V_a$ and $0<|a,-x|=\pi-\theta<\pi/2$, hence $q\ge2$.
The preceding proof gives $\dim Y_p=q-2$ and $\xi_p(x)\in Y_p$.

Since every  $x\in D$ is a contact point of some $a\in D$, we have $\xi_p(D)\subset Y_p$.

\begin{lem}\label{uniform}
Let $0<t<\pi/2$. If $\overline B_t^{S_a}(a)\subset V_a$ for some
$a\in D$, then $\overline B_t^{S_p}(p)\subset V_p$ for every $p\in D$.
\end{lem}

\begin{proof}
Fix $p\in D$ and $z\in S_p$ with $0<r=|p,z|\le t$.
For $y\in S_a$ with $|a,y|=\pi-r$, we have
$-y\in V_a$.  The proof of Lemma \ref{supports} implies that the directions $\xi _p (y)$  form a full-dimensional round sphere in the $(q-2)$-dimensional  space $Y_p$.

By \cite[Lemma~2.10]{CM15} we find $y\in S_a$ as above, such that
 $\xi_p(y)$ is antipodal to $\log_p z\in\Sigma_p S_p\subset Y_p$.
Then $y'pz$ is a geodesic of length $\pi$ and, by the computation in
the proof of Lemma~\ref{supports}, $|z,x|\ge\pi-|y',x|=r$ for every
$x\in D$. Thus $z\in V_p$.
\end{proof}

Recall that a closed subset of a metric space has reach at least
$s>0$ if each point at distance less than $s$ from the subset has
a unique nearest point in it.

\begin{prop}\label{regularity}
The set $D$ is an $(n-q)$-dimensional $C^{1,1}$ submanifold of $\sigma$
without boundary.
\end{prop}

\begin{proof}
We first claim the existence of  $a\in D$ such that $a$ is interior to $V_a$ in $S_a$.

The map $x\mapsto V_x$  is upper
semicontinuous by definition. By Fort's theorem \cite{Fo51}, it is continuous in the
Hausdorff metric at some $p\in D$.

Choose a point $b$ in the interior of $V_p$ relative to $S_p$ with $0<|p,b|<\frac \pi 2$.  Choose  $\delta >0$ such that the ball of radius $2\delta$ in $S_p$ around $b$ is contained in $V_p$.   Extend $bp$ beyond
$p$ in $S_p$ by $\varepsilon>0$ to $a_\varepsilon$ and choose
$p_\varepsilon\in D$ nearest to $a_\varepsilon$.
Since $|p,p_\varepsilon|\le 2\varepsilon$, we have
$V_{p_\varepsilon}\to V_p$. Choose $b_\varepsilon\in V_{p_\varepsilon}$
converging to $b$.  Since $V_{p_{\varepsilon}}$ and $V_p$ are convex sets of the same dimension, for all $\varepsilon$ small enough, the ball $B_{\varepsilon}$ of radius $\delta$ in $S_{p_\varepsilon}$ around $b_\varepsilon$ is contained in $V_{p_\varepsilon}$.

For small $\varepsilon$ let $c_\varepsilon\in a_\varepsilon b_\varepsilon$
satisfy $|a_\varepsilon,c_\varepsilon|=\varepsilon$.
Both endpoints $a_{\varepsilon}$ and $b_{\varepsilon}$  lie in $V_{p_\varepsilon}$, so $c_\varepsilon$ does as well.
Since $|a_\varepsilon,p|=\varepsilon$ and
$\angle_{a_\varepsilon}(p,c_\varepsilon)
=\angle_{a_\varepsilon}(b,b_\varepsilon)\to0$, we obtain
\[
 |p,p_\varepsilon|\le |p,c_\varepsilon|+|c_\varepsilon,p_\varepsilon|
 \le 2|p,c_\varepsilon|=o(\varepsilon).
\]
Thus $|a_\varepsilon,p_\varepsilon|\sim\varepsilon$ and
$\angle_{a_\varepsilon}(p,p_\varepsilon)\to0$.

Therefore $\angle _{p_\varepsilon}(a_\varepsilon, b_\varepsilon) \to \pi$.   Thus, for $\varepsilon$ small enough, we find a point $\tilde b_{\varepsilon}$ in $B_{\varepsilon} \subset V_{p_{\varepsilon}}$ such that  $p_\varepsilon$ lies on the geodesic between $a_\varepsilon$ and $\tilde b_\varepsilon$.
Hence, $p_{\varepsilon}$  is an interior point of $V_{p_\varepsilon}$, proving the claim.

Choose $0<s<\pi/2$ with $\overline B_s^{S_a}(a)\subset V_a$.
By Lemma~\ref{uniform}, $\overline B_s^{S_p}(p)\subset V_p$ for all
$p\in D$. This implies that $D$ has reach at least $s$ in $\sigma$.
Indeed, let $p\in D$ be nearest to $z$ with $0<|p,z|<s$.
Since $z\in V_p\subset S_p$, we can extend $pz$ in $S_p$ to a
segment $py$ of length $s$. Then $y\in V_p$. For any other nearest
point $p'$ we would have
\[
  s\le |p',y|\le |p',z|+|z,y|=s.
\]
Thus $yp'$ and $yp$ extend $yz$ to the same length in the round
sphere, so $p'=p$.

By \cite[Section~6.2]{KL22}, the unit normals to $D$ at $p$ are
precisely the initial directions of short nonconstant segments from
$p$ in $\sigma$ ending in $V_p$. These form $\Sigma_p S_p$.
Hence the normal cone is $T_pS_p$ and its polar in $T_p\sigma$ is
the linear tangent cone $T_pD=(\spn V_p)^\perp$, of dimension $n-q$.
The conclusion follows from \cite[Proposition~1.4]{Ly05}.
\end{proof}

\subsection{Contact sets and tangent spaces}\label{sec:tangents}

\begin{prop}\label{tangents}
For every $z\in D$ the contact set $C(z)$ is finite. Moreover,
$T_aD=T_zD$ for every $a\in C(z)$.
\end{prop}

An accumulation point $a$ of $C(z)$ would give rise to a unit vector
in $T_aD$ normal to $D$ at every contact of $a$. We will use
\eqref{contacts} to rule this out.

For $w\in D$ write $E_w=(T_wD)^\perp=\spn V_w$, so that
$S_w=E_w\cap\sigma$. If $a\in C(w)$, then $-a\in V_w$. Thus
$a\in E_w$ and, by symmetry, $w\in E_a$.
By the proof of Proposition~\ref{regularity}, we can choose $0<t<\pi/2$
smaller than the reach of $D$ in $\sigma$ such that
$\overline B_t^{S_w}(w)\subset V_w$ for all $w\in D$.

Let $z\in D$ and $a,b\in C(z)$. For any $w\in D$ the paths
$wa'(-z)'$ and $wb'(-z)'$ join antipodes and have length
$\theta+(\pi-\theta)=\pi$ by \eqref{distance}. Thus \eqref{angles}
gives $|\xi_w(a),\xi_w(b)|=\angle_z(a,b)$. Since
$a=\cos\theta\,z+\sin\theta\,\log_z a$ and
$b=\cos\theta\,z+\sin\theta\,\log_z b$, we obtain
\begin{equation}\label{chord}
  |a-b|=2\sin\theta\,\sin\frac{|\xi_w(a),\xi_w(b)|}{2}.
\end{equation}

Fix $w\in D$. For a unit vector $v\in T_wS_w=E_w\cap w^\perp$ put
\[
  y=\exp_{-w}(tv),
  \qquad I_w(v)=\xi_w(y).
\]
Since $-y\in V_w$, \eqref{angles} and the proof of Lemma~\ref{uniform}
show that $I_w$ maps $\Sigma_w S_w$ isometrically onto a
full-dimensional round sphere $\tau_w\subset Y_w$. In particular,
$I_w(\log_w a)=\xi_w(a)$ for $a\in C(w)$.

For $x\in D$ we have $|w,x'|=\theta$ by \eqref{distance} and
$|w,y'|=|w,y|=\pi-t$ by \eqref{eq:antipode} since $-y\in V_w$.
Thus $wy'(-w)'$ is a geodesic of length $\pi$.
If the triangle $x'wy'$ has perimeter less than $2\pi$, then CAT(1)
angle comparison and the spherical law of cosines give
\begin{equation}\label{cosine-bound}
  \ip{x}{y}=\cos|x',y'|
  \le -\cos\theta\cos t+\sin\theta\sin t\cos|\xi_w(x),I_w(v)|.
\end{equation}
If the perimeter is at least $2\pi$, then $|x',y'|\ge\pi+t-\theta$, so
\[
  \cos|x',y'|\le\cos(\pi+t-\theta)
  =-\cos\theta\cos t-\sin\theta\sin t.
\]
This gives the same bound. Substituting $y=-\cos t\,w+\sin t\,v$
into \eqref{cosine-bound}, we obtain
\begin{equation}\label{hinge}
  \ip{x}{v}-\cot t\,(\ip{x}{w}-\cos\theta)
  \le \sin\theta\cos|\xi_w(x),I_w(v)|.
\end{equation}
For $x\in C(w)$ we have equality, since by \eqref{angles} the hinge
$x'wy'$ has the same angle and leg lengths as the spherical hinge $xwy$.

\begin{lem}\label{link}
Let $w\in D$ and $b\in E_w$. If $a$ is a nearest point to $b$ in
$C(w)$ with respect to the Euclidean distance, then $b\in E_a$.
\end{lem}

\begin{proof}
Put $A=\xi_w(D)\subset Y_w$, $B=\xi_w(C(w))\subset\tau_w$ and
$\eta=\xi_w(a)$. We first show that
\[
  I_w(v)\in V_\eta^{\tau_w}A \quad\Longrightarrow\quad v\in E_a.
\]
Indeed, the right-hand side of \eqref{hinge} is then maximal at $a$,
where equality holds. Thus the linear function
$x\mapsto\ip{x}{v-\cot t\,w}$ attains its maximum on $D$ at $a$.
Hence $v-\cot t\,w\in E_a$ and therefore $v\in E_a$, since $w\in E_a$.

We claim that the same implication holds with $B$ in place of $A$.
For any $x\in D$ the antipodes of $\xi_w(x)$ in $\Sigma_w S_w$ are
precisely the directions $-\log_w d$ with $d\in C(w)$. Indeed, a
segment of length $\pi-\theta$ from $w$ in $\sigma$ completes $x'w$
to a semicircle exactly when its endpoint belongs to $-D$, hence
to $-C(w)$. Under $I_w$ these directions correspond to $-B$.
Applying Lemma~\ref{supports} in $Y_w$ to the full-dimensional spheres
$\tau_w$ and $\Sigma_w S_w$ identified by $I_w^{-1}$, we obtain
\[
  S_\eta^{\tau_w}A=S_\eta^{\tau_w}B.
\]
Hence $I_w^{-1}(V_\eta^{\tau_w}B)$ lies in the linear span of
$I_w^{-1}(V_\eta^{\tau_w}A)$, and thus in $E_a$.

Write $b=\lambda w+\mu v$ with $v\in\Sigma_w S_w$ and $\mu\ge0$.
If $\mu=0$ the conclusion is immediate. Otherwise, since $\ip{w}{x}=\cos\theta$
on $C(w)$, the nearest point $a$ maximizes $\ip{v}{x}$ on $C(w)$.
By equality in \eqref{hinge} this means that $I_w(v)\in V_\eta^{\tau_w}B$.
Thus $v\in E_a$ and $b\in E_a$.
\end{proof}

\begin{proof}[Proof of Proposition~\ref{tangents}]
Suppose that $C(z)$ is infinite for some $z\in D$. Since $C(z)$ is
compact, we can choose $a_i,a\in C(z)$ with $a_i\ne a$ and $a_i\to a$.
Passing to a subsequence, we may assume that the directions $\log_a(a_i)$
converge to a direction $u$ in the tangent space $T_aD$.

We claim that $u\in E_w$ for every $w\in C(a)$. Fix such a $w$ and put
$\alpha=\xi_w(a)$, $\beta_i=\xi_w(a_i)$ and $\delta_i=|\alpha,\beta_i|$.
By \eqref{chord}, $|a-a_i|=2\sin\theta\,\sin(\delta_i/2)$, so $0<\delta_i<\pi$
for all large $i$. Since $\alpha\in\tau_w$ and $\beta_i\in Y_w$,
we can extend $\beta_i\alpha$ beyond $\alpha$ in $\tau_w$ to an
antipode of $\beta_i$ by the antipode extension property in $Y_w$
from Section~\ref{sec:spherical-geometry}. Let $I_w(v_i)$ be
the midpoint of the added segment. Then
\[
  |\alpha,I_w(v_i)|=\frac{\pi-\delta_i}{2},
  \qquad |\beta_i,I_w(v_i)|=\frac{\pi+\delta_i}{2}.
\]
The difference of the two cosines is $2\sin(\delta_i/2)$. Thus
\eqref{chord} and \eqref{hinge}, with equality in \eqref{hinge} at $a$, give
\begin{align*}
  |a-a_i|&=\sin\theta\,\bigl(\cos|\alpha,I_w(v_i)|-\cos|\beta_i,I_w(v_i)|\bigr)\\
          &\le \ip{a-a_i}{v_i}+\cot t\,\ip{a_i-a}{w}.
\end{align*}
Dividing by $|a-a_i|$ and using $(a_i-a)/|a_i-a|\to u$ and
$w\perp T_aD$, we obtain $\ip{u}{v_i}\to-1$. Thus $v_i\to -u$
and $u\in E_w$, as claimed.

Choose $0<\varepsilon<t$ and put $b=\exp_a(\varepsilon u)$.
For every $w\in C(a)$ we have $a,u\in E_w$, hence $b\in S_w$.
Choose $x_w\in C(w)$ nearest to $b$. Since chord length is strictly
increasing in spherical distance, Lemma~\ref{link} gives
$b\in S_{x_w}$. Since $|b,x_w|\le |b,a|=\varepsilon<t$, we obtain
$b\in V_{x_w}$. Thus all $x_w$ coincide with the unique nearest
point $x$ to $b$ in $D$.

Since $x,a\in C(w)$, we have $\ip{x-a}{w}=0$ for every $w\in C(a)$.
Since $\cos\theta\ne0$, \eqref{contacts} gives $a\in\spn C(a)$. Hence
$\ip{x-a}{a}=0$, so $x=a$.
This gives $b\in S_a$, so $u=\log_a b\in E_a$, a contradiction.
Thus $C(z)$ is finite for every $z\in D$.

Finally, let $a\in C(z)$. Since $C(z)$ is finite, $a$ is the unique
nearest point in $C(z)$ to every point in a neighborhood of $a$ in
$E_z$. By Lemma~\ref{link} this neighborhood lies in $E_a$.
Thus $E_z\subset E_a$. Both spaces have dimension $q$, so $E_z=E_a$
and $T_zD=T_aD$.
\end{proof}

\begin{proof}[Proof of Theorem~\ref{thm:spherical}]
By Proposition~\ref{regularity}, $D$ is a $C^{1,1}$ submanifold of
$\sigma$ without boundary. By Proposition~\ref{tangents}, $T_aD=T_wD$
whenever $a\in C(w)$. Since $D$ is compact and pointwise extremal,
Proposition~\ref{criterion} implies that $D$ is finite.
\end{proof}

\section{A finite trace}\label{sec:finite-trace}

We begin the proof of Theorem~\ref{thm:main} by selecting a minimal
set with finite intersection with $\Si$, using the common
constructions of Section~\ref{sec:recurrent-flats} and the spherical
rigidity theorem of Section~\ref{sec:spherical}. This will give a
point near which pairs are incompressible in the next section.

Throughout Sections~\ref{sec:finite-trace}--\ref{sec:singular-spheres}
we assume that $X$ is irreducible and non-Euclidean and that
$\Ga$ acts geometrically on $X$. We argue by contradiction in
Theorem~\ref{thm:main} and make the standing assumption
\begin{equation*}\tag{A}\label{ass:no-antipodes}
                  \text{No two minimal points are antipodal.}
\end{equation*}
The action on $X$ is minimal in the sense that no proper nonempty
closed convex subset is invariant. Indeed, any such invariant subset
would be at bounded distance from all points of $X$ by cocompactness,
and geodesic completeness then forces it to equal $X$. By
\cite[Theorem~M]{CMfixed}, $\Ga$ fixes no point at infinity, since
its image is discrete and $X$ has no Euclidean factor. Thus the
action is geometrically dense (minimal on $X$ and without fixed
points at infinity). We use the invariant radius estimate
\cite[Theorem~8]{Ricks} in the form
\begin{equation}\label{eq:radius}
                  \inf_{\xi\in\geo X}|\xi,M|_H>\pi/2
\end{equation}
for every nonempty closed invariant subset $M\subset\geo X$.
The infimum is attained by compactness of $\geo X$ and lower
semicontinuity. If it were at most $\pi/2$, the circumradius of
$M$ in the Tits metric, i.e.\ $\inf_{\xi\in\tits X}\sup_{m\in M}|\xi,m|_T$,
would be at most $\pi/2$ and $X$ would split.

We have $n\geq2$, since for $n=1$ all distinct ideal points are
antipodal, while every minimal set has more than one point.
Apply the construction from Section~\ref{sec:recurrent-flats} with
$G$ the image of $\Ga$ and fix $\Si,\rho_\Si,K,\rho_K,J$ for the
remainder of the proof of Theorem~\ref{thm:main}. The set $K$
consists of minimal points, so by \eqref{ass:no-antipodes} it is
contained in an open hemisphere. In particular $K^J\ne\varnothing$.

A \emph{chart} is a map $h:K\to\tits X$ of the form $h=T|_K$
for $T\in\EE$. Since $K$ is incompressible and contained in an open
hemisphere, every chart is an isometric embedding. We call $h(K)$
a \emph{chamber}. For a chart into $\Si$, the map $h$ extends
uniquely to a linear isometric embedding of $\spn K$ into $\R^n$
after identifying $\Si$ with the unit sphere. We use the same
letter for this extension.

We choose a minimal set $M$ by minimizing the diameter among the
minimal sets represented by fixed points of $J$. A two-sided collapse
of the trace $A=M\cap\Si$ yields a subset $D\subset A$. We use the
minimality of the diameter to show that $D$ is pointwise extremal
and that each point of $A$ is determined by its farthest points in $D$.

For a nonempty compact subset $B\subset\Si$ put
\[
      f_B(z)=\min_{b\in B}\ip{z}{b}\qquad(z\in\Si),\qquad
      \mu_B=\min_{z\in B}f_B(z)=\cos\diam B,
\]
where the diameter is spherical. In particular, if $A=M\cap\Si$ is
the trace of a closed invariant set $M$, then
$f_A(w)=\cos|w,M|_H$ for $w\in\Si$, by \eqref{eq:trace}.

\begin{prop}\label{prop:finite}
Under the standing assumption \eqref{ass:no-antipodes}, there exists a minimal set $M\subset\geo X$ with finite trace $M\cap\Si$.
\end{prop}

\subsection{A minimal diameter}

Identify $\Si$ with the unit sphere in $\R^n$. We minimize the
diameter among the minimal sets represented by points of $K^J$.

For $z\in K$ the function $|\cdot,M_z|_H$ is constant on $M_z$
and we use the Tits angle for the diameter of $M_z$.
By \eqref{ass:no-antipodes}, \eqref{eq:trace} and \eqref{eq:chart},
\[
       \diam M_z=\diam(M_z\cap\Si)=\max_{h,k}|hz,kz|_T,
\]
where the maximum is taken over charts into $\Si$. In particular,
$z\mapsto\diam M_z$ is $2$-Lipschitz. Choose $x\in K^J$ minimizing
this function on the compact set $K^J$ and put
\[
      M=M_x,\qquad A=M\cap\Si,\qquad \mu=\mu_A.
\]
By \eqref{eq:radius}, $\diam A=|x,M|_H>\pi/2$, and the compact
set $A$ contains no antipodes. Thus $-1<\mu<0$. Moreover,
$\rho_K M=Jx=\{x\}$ by \eqref{eq:chart}.

\begin{lem}\label{lem:variation}
For every $y\in K$,
\[
                  \min_{b\in A}\ip{y}{b}\leq\mu\ip{x}{y}.
\]
\end{lem}
\begin{proof}
Put $s=\min_{b\in A}\ip{y}{b}$ and let $v$ be the point of least norm
in $\conv(Jy)$. For any two charts $h,k$ into $\Si$ and any $w\in Jy$,
we have $hx\in A$ and $kw\in M_y\cap\Si$. Hence
\[
       |hx,kw|_T\leq |kw,M|_H=|y,M|_H=\max_{b\in A}|y,b|_T.
\]
Thus $\ip{hx}{kw}\geq s$. By linearity, $\ip{hx}{kv}\geq s$,
and similarly $\ip{hv}{kx}\geq s$.

For $t>0$ the point $x_t=(x+tv)/|x+tv|$ lies in $K^J$.
Choose charts $h,k$ into $\Si$ realizing $\diam M_{x_t}$. By the
choice of $x$ we have $\ip{hx_t}{kx_t}\leq\mu$. Since
$\ip{hx}{kx}\geq\mu$, the preceding estimates give
\[
       \mu|x+tv|^2
       \geq \ip{hx+thv}{kx+tkv}
       \geq \mu+2ts-t^2|v|^2.
\]
Subtracting $\mu$, dividing by $2t$ and letting $t\downarrow0$ yields
$s\leq\mu\ip{x}{v}=\mu\ip{x}{y}$, since $x$ is fixed by $J$.
\end{proof}

\subsection{Application of spherical rigidity}

\begin{proof}[Proof of Proposition~\ref{prop:finite}]
For each $z\in\Si$, the function $\angle_T(\cdot,z)$ is lower
semicontinuous on $M$ in the cone topology. Each of these functions
is continuous on a dense $G_\delta$ set \cite{Fo51}. By Baire's theorem
choose $m\in M$ at which these functions are continuous for a countable dense
subset of $\Si$. The triangle inequality in the $z$-variable and
compactness of $\Si$ give continuity at $m$ uniformly in $z\in\Si$.

Since $\rho_K M=\{x\}$, Lemma~\ref{lem:simultaneous-collapse}
provides a sequence $(\ga_i)$ such that both $\ga_i|_A$ and
$\ga_i^{-1}|_A$ converge uniformly to $m$ in the cone topology.

Put $D=D_\Si(m)$. By the antipode extension property and
Corollary~\ref{cor:trace}, $D$ is a nonempty compact subset of $A$. By \eqref{eq:antipode},
\begin{equation}\label{eq:limits}
       \lim_i\angle_T(\ga_i^{\pm1}b,z)
         =\angle_T(m,z)=\max_{d\in D}|z,d|_T
\end{equation}
uniformly in $b\in A$ and $z\in\Si$.

We claim that
\begin{equation}\label{eq:bal}
                         \mu A\subset\conv D.
\end{equation}
Fix $a\in A$ and $z\in\Si$ and put
$w_i=\rho_\Si\ga_i^{-1}z$ and $y_i=\rho_K w_i$.
Recall that $|\cdot,M|_H$ is lower semicontinuous and $\Ga$-invariant,
so $|\rho_K w_i,M|_H\leq |w_i,M|_H$ by approximating $\rho_K$ by
elements of $\Ga$. Since $f_A=\cos|\cdot,M|_H$ on $\Si$, we have
$f_A(w_i)\leq f_A(y_i)$. Using that $\rho_\Si$ is $1$-Lipschitz and
fixes $A$, we obtain
\[
  \min_{b\in A}\cos\angle_T(\ga_i b,z)
    \leq f_A(w_i)\leq f_A(y_i)
    \leq \mu\ip{x}{y_i}\leq\mu\ip{a}{z}.
\]
The third inequality is Lemma~\ref{lem:variation}. For the last,
we used $\rho_K\rho_\Si\ga_i^{-1}a=x$ and $\mu<0$. By
\eqref{eq:limits}, the left-hand side converges to $f_D(z)$. Since
$f_D(z)\leq\ip{z}{\mu a}$ for every $z\in\Si$, separation gives
$\mu a\in\conv D$, proving \eqref{eq:bal}.

For $a\in A$ put $D_a=\{d\in D:\ip{a}{d}=\mu\}$. Taking the scalar
product with $a$ in a convex representation of $\mu a$ by points of
$D$, we see that only points of $D_a$ can occur with positive
coefficients. Thus
\[
                       \mu a\in\conv D_a\qquad(a\in A).
\]
In particular $D_a\ne\emptyset$ for every $a\in D$. Hence
$\mu_D=\mu$ and $\diam D=\diam A\in(\pi/2,\pi)$. By \eqref{eq:bal},
$D$ is pointwise extremal.

Take an ultrapower of $\tits X$ equipped with the Tits angle,
using a nonprincipal ultrafilter $\omega$ on $\N$. Thus points
are sequences modulo zero $\omega$-limit distance, and distances
are given by the $\omega$-limits of their Tits angles.
This is a CAT(1) space of geometric dimension at most $n-1$
\cite[Lemma~11.1]{Lyt05}.
The ultralimit contains two round spheres
$\Si_\omega$ and $\Si'_\omega$ obtained as the ultralimits
of $\Si$ and $\ga_i\Si$, respectively. In particular its dimension
is $n-1$. For $z\in\Si$, we denote the corresponding points in
$\Si_\omega$ and $\Si'_\omega$ by $z$ and $z'$,
respectively. For $a\in A$ and $z\in\Si$, the uniform angular convergence in
\eqref{eq:limits} gives
\[
                         |a,z'|=|a',z|=\angle_T(m,z).
\]
In particular the antipodes of $a$ on the second sphere are precisely
$(-D)'$, and those of $a'$ on the first are $-D$.
Theorem~\ref{thm:spherical} therefore implies that $D$ is finite.

Finally, for each $a\in A$ the convex hull of $D_a$ lies in the
hyperplane $\{v:\ip{a}{v}=\mu\}$ and contains the orthogonal projection
$\mu a$ of the origin onto this hyperplane. Hence $\mu a$ is the unique
point of least norm in $\conv D_a$. Since $\mu\ne0$, the set $D_a$
determines $a$. There are only finitely many subsets of $D$, so $A$
is finite.
\end{proof}

\section{Local incompressibility at an isolated trace}\label{sec:local-inc}

We use the existence of a finite trace to prove that a single
isolated point of the trace forces uniform Tits separation of the
minimal set and local incompressibility near its points.
For this we compare parallel sets of lines pointing towards the
minimal set, establishing the local geometric input for
Section~\ref{sec:chambers}.

We adapt the parallel-set comparison method of \cite[Section~3]{no3}.

\begin{prop}[Local incompressibility]\label{prop:local}
Let $M$ be a minimal set such that $A=M\cap\Si$ has an isolated point. Then the points
of $M$ are uniformly separated in the Tits angle. There exists $\beta>0$ such that, for
every line $c$ pointing towards $a\in M$,
\begin{equation}\label{eq:common}
 B_\beta(a)\subset\tits P(c).
\end{equation}
In particular, for all $a\in M$, $\xi\in B_\beta(a)$, $x\in X$ and $T\in\EE$,
\[
        \angle_x(a,\xi)=\angle_T(a,\xi)=\angle_T(Ta,T\xi).
\]
\end{prop}

For the remainder of this section we fix a minimal set $M\subset\geo X$
whose trace $A=M\cap\Si$ has an isolated point, as in
Proposition~\ref{prop:local}. All auxiliary lemmas below are in this
setting. Their constants are independent of the choices of points,
flats and parallel sets; they may depend on $M$.

\subsection{Round spheres with prescribed antipodes}

Isolation in the trace gives uniform separation and a gap in the
possible angles to antipodes of minimal points in $M$. This allows
us to change one endpoint of a round sphere while retaining a
spherical neighborhood of the other endpoint.

We will use Lemma~\ref{lem:sphere_extension} for the construction
of round spheres with prescribed antipodes.

\begin{lem}\label{lem:gap}
There exists $s>0$ such that distinct points of $M$ have Tits angle at least $s$.
If $a\in M$ and $\hat a\in\Ant(a)$, then for every $m\in M$ we have
\begin{equation}\label{eq:gap}
    \angle_T(\hat a,m)=\pi
    \quad\text{or}\quad
    \angle_T(\hat a,m)\leq\pi-s.
\end{equation}
Moreover, let $\si$ be a top-dimensional round sphere, $a\in M\cap\si$
and $m\in M\cap\Ant(-a)$. Then there is a top-dimensional round sphere $\si'$
containing $m,-a$ with
\[
          \ol B_{s/3}(-a)\cap\si'=\ol B_{s/3}(-a)\cap\si.
\]
\end{lem}
\begin{proof}
Choose an isolated point $p\in A$ and $0<s<\pi/8$ with
$B_{4s}(p)\cap A=\{p\}$; here $-p$ is taken in $\Si$.
We have $\Ant(M)\cap\Si=-A$ by Corollary~\ref{cor:trace}. Since
$B_{4s}(-p)\cap(-A)=\{-p\}$, either $-p\in\Ant(m)$
or $|-p,\Ant(m)\cap\Si|_T\geq 4s$.
Hence \eqref{eq:antipode} gives
\[
 \angle_T(-p,m)=\pi
 \quad\text{or}\quad
 \angle_T(-p,m)\leq\pi-4s.
\]

By lower semicontinuity,
\[
                  U=\{m\in M:\angle_T(-p,m)=\pi\}
\]
is a nonempty relative cone-open subset of $M$.

For $m\in U$ and $\xi\in\Si$ at distance $s$ from $-p$, the
farthest point of $A$ from $\xi$ is $p$. By the trace formula \eqref{eq:trace},
\[
        \pi-s\leq \angle_T(m,\xi)\leq |\xi,M|_H
                            =\max_{b\in A}|\xi,b|_T=\pi-s.
\]
Lemma~\ref{lem:sphere_extension} gives a top-dimensional sphere $\si$
containing $-p,m$ with $\ol B_s(-p)\cap\si=\ol B_s(-p)\cap\Si$.
If $m'\in M$ and $\angle_T(m,m')<s$, then every
$\hat m'\in\Ant(m')\cap\si$ satisfies
\[
          |\hat m',-p|_T=\pi-|\hat m',m|_T\leq\angle_T(m,m')<s.
\]
Thus $\hat m'\in\Si$ and its antipode in $\Si$ belongs to
$A\cap B_s(p)=\{p\}$. This shows that $m'$ has exactly one antipode in
$\si$, namely $-p$, so $m'=m$ by the antipode extension property.
By minimality, the $\Ga$-translates of $U$ cover $M$, giving separation
at every point of $M$.

For \eqref{eq:gap}, let $a\in M$, $\hat a\in\Ant(a)$ and pull
from $\hat a$ and use a limit operator $T$ of the pulling sequence.
By Lemma~\ref{lem:pulling},
\[
      \pi-\angle_T(\hat a,m)=\angle_T(Ta,Tm).
\]
By separation the right-hand side is either zero or at least $s$.

Finally, let $\si$, $a\in M\cap\si$ and $m\in M\cap\Ant(-a)$ be
as in the last assertion. For any $\hat m\in\Ant(m)\cap\si$ distinct
from $-a$, the gap \eqref{eq:gap} gives $|\hat m,a|_T\leq\pi-s$, hence
$|\hat m,-a|_T\geq s$. For $\xi\in\si$ at distance $s/3$ from $-a$,
the closest antipode of $m$ in $\si$ is consequently $-a$. By \eqref{eq:antipode},
\[
          \angle_T(m,\xi)=\pi-|\xi,\Ant(m)\cap\si|_T=\pi-s/3.
\]
Lemma~\ref{lem:sphere_extension} applies with $p=-a$ and $\hat p=m$.
\end{proof}

\subsection{Flats with a prescribed endpoint}

The preceding construction lets us move top-dimensional flats close
to a prescribed point with a prescribed positive endpoint in $M$.
We deduce that the flats containing the two endpoints of a line
with positive endpoint in $M$ are coarsely dense in its parallel set.

\begin{lem}[Moving a based flat]\label{lem:move}
There exists $C>0$ with the following properties.
\begin{enumerate}
\item[(i)] Let $F_0$ be an $n$-flat through $o$ and $a\in M\cap\tits F_0$.
For any $x\in X$ and $m\in M$, there exist $\ga\in\Ga$ and an $n$-flat $F'$
with antipodes $m,\ga(-a)$ at infinity such that
\[
                  |x,\ga o|\leq C,\qquad |x,F'|\leq C.
\]
\item[(ii)] Let $c$ be a line with an endpoint in $M$.
Then the union of the $n$-flats having both endpoints of $c$ at
infinity is $C$-dense in $P(c)$.
\end{enumerate}
\end{lem}
\begin{proof}
Fix a compact set $Z\subset X$ meeting every $\Ga$-orbit
and a metric $d_\infty$ on $M$ inducing its cone topology.

We first show that there are $\eps,C_0>0$ with the following
property. Let $F_0$ be an $n$-flat through a point $o\in Z$
and let $a\in M\cap\tits F_0$. Then for every $m\in M$ with
$d_\infty(a,m)<\eps$ there exists an $n$-flat $F'$ with
$m,-a\in\tits F'$ as antipodes and $|o,F'|\leq C_0$.

Suppose otherwise. Then there are $n$-flats $F_i$ through
points $o_i\in Z$ and points $a_i\in M\cap\tits F_i$ and
$m_i\in M$ with $d_\infty(a_i,m_i)\to 0$ such that every
$n$-flat containing $m_i$ and $-a_i$ at infinity has
distance greater than $i$ from $o_i$.
Passing to a pointed limit $F_\infty$ of the $F_i$, we may
assume that $a_i\to a$, $-a_i\to-a$ and $m_i\to a$ in the
cone topology.

By lower semicontinuity,
$\angle_T(m_i,-a_i)\to\pi$.
Since $M$ satisfies the angular gap \eqref{eq:gap},
we have $\angle_T(m_i,-a_i)=\pi$ for all sufficiently
large $i$.
Lemma~\ref{lem:gap} and sphere realization therefore
provide $n$-flats $F'_i$ with $m_i\in\tits F'_i$ and
\[
    \ol B_{s/3}(-a_i)\cap\tits F_i\subset\tits F'_i.
\]
By construction, $|o_i,F'_i|\to\infty$.
Hence, by Lemma~\ref{lem:escaping},
there exists $w\in\geo X$ such that
\[
    \{a\}\cup
    \bigl(\ol B_{s/3}(-a)\cap\tits F_\infty\bigr)
    \subset\ol B_{\pi/2}(w).
\]
The closed ball on the right is $\pi$-convex. Every semicircle in
$\tits F_\infty$ from $a$ to $-a$ contains a short segment from $a$
to a point of the spherical ball about $-a$. Thus the entire sphere
$\tits F_\infty$ is contained in $\ol B_{\pi/2}(w)$. This contradicts
the antipode extension property.
This proves the claim.

To prove (i), we may translate the configurations
$(F_0,o,a)$ and $(x,m)$ independently so that $o,x\in Z$.
By minimality and compactness of $M$, there exists a
finite set $\mathcal G\subset\Ga$ such that for any $a,m\in M$
there is some $\ga\in\mathcal G$ with
$d_\infty(a,\ga^{-1}m)<\eps$.
By the claim, there exists an $n$-flat $F''$ with
$\ga^{-1}m,-a\in\tits F''$ and $|o,F''|\leq C_0$.
Put $F'=\ga F''$.
Since $\mathcal G$ is finite and $Z$ is compact, both $|x,\ga o|$
and $|x,F'|$ are uniformly bounded.
This proves (i).

To prove (ii), orient $c$ so that $a=c(+\infty)\in M$ and fix an
$n$-flat with an ideal point in $M$; such a flat exists since $M$
meets $\Si$. Given any point of $P(c)$, let $l$ be the line through
that point parallel to $c$, oriented towards $a$, with that point
as $l(0)$.
By (i), for every $i\in\N$ there exists an $n$-flat $F_i$
with $a\in\tits F_i$ and $|l(-i),F_i|\leq C$.
Choose a line $l_i\subset F_i$ oriented towards $a$ and
parametrized such that $|l_i(-i),l(-i)|\leq C$.
By contraction along asymptotic rays,
\[
    |l_i(t),l(t)|\leq C\qquad(t\geq-i).
\]
Passing to a pointed limit of the $F_i$ at $l_i(0)$,
we obtain an $n$-flat $F_\infty$ containing a line
parallel to $l$.
In particular, $F_\infty$ contains both endpoints of $c$ at infinity,
lies in $P(c)$ and satisfies $|l(0),F_\infty|\leq C$.
This proves (ii).
\end{proof}

\subsection{Comparison of parallel sets}

We use this coarse density to compare boundary-minimal convex subsets
of the parallel sets by isometric embeddings with uniform control
on the images of prescribed points.

In this subsection all parallel sets are parallel sets $P(a,\hat a)$
of lines with $a\in M$. Call an $n$-flat in $P(a,\hat a)$ with
$a,\hat a$ in its ideal boundary a \emph{marked flat}. By
Lemma~\ref{lem:move}, the union of the marked flats is $C$-dense in
$P(a,\hat a)$. Put $C_1=C+\Lambda$, where $\Lambda$ is the uniform
Hausdorff bound for parallel $n$-flats in \eqref{eq:width}.

A closed convex set $Y$ is \emph{boundary-minimal} if no proper closed
convex subset of $Y$ has ideal boundary $\geo Y$. We use the
convex-core construction of \cite[Proposition~2.2]{Leeb}.

\begin{lem}\label{lem:parallelcore}
Every parallel set $P=P(a,\hat a)$ of a line with $a\in M$ contains
a boundary-minimal closed convex subset $K_P\subset P$ with
$\geo K_P=\geo P$. Every such subset is $C_1$-dense in $P$.
If $Y\subset X$ is nonempty, closed, convex and boundary-minimal and
$Z\subset X$ is nonempty, closed and convex with $\geo Y\subset\geo Z$, then
nearest-point projection to $Z$ is isometric on $Y$.
\end{lem}
\begin{proof}
The ideal boundary of $P$ contains a top-dimensional round sphere
which cannot bound a round hemisphere. Thus the existence of $K_P$
follows from \cite[Proposition~2.2]{Leeb}. By
\cite[Sublemma~2.3]{Leeb}, every marked flat in $P$ has a parallel
copy in $K_P$. The $C$-density of marked flats and \eqref{eq:width}
give the $C_1$-density of $K_P$. For the projection assertion, we include the argument from \cite{no3}.
Since $\geo Y\subset\geo Z$, the convex function $|\cdot,Z|$ is
bounded above on each ray in $Y$ and hence nonincreasing there.
Thus every nonempty sublevel in $Y$ has full ideal boundary $\geo Y$.
By boundary minimality the function is constant on $Y$, say equal
to $h$. For $y\in Y$ we have $|y,\pi_Z y|=h$ and every point of
$Y$ is at distance at least $h$ from $\pi_Z y$. It follows that
$\pi_Y\pi_Z y=y$. Since both projections are $1$-Lipschitz,
$\pi_Z|_Y$ is isometric.
\end{proof}

For each parallel set $P$ as above choose a boundary-minimal
$K_P\subset P$ with $\geo K_P=\geo P$. The next lemma holds for every
such choice.

\begin{lem}\label{lem:based}
Let $P,Q$ be parallel sets of lines with a positive endpoint in
$M$. For any $x\in K_P$ and $y\in Q$ there exists an isometric
embedding $\varphi:K_P\to Q$ with $|\varphi(x),y|\leq 4C$.
\end{lem}
\begin{proof}
Write $P=P(a,\hat a)$ and $Q=P(a',\hat a')$, where $a,a'\in M$.

\emph{Common negative endpoint.} Suppose $\hat a=\hat a'$.
Pull from $\hat a$ along the ray from $x$ and denote by $f$ the
map supplied by Lemma~\ref{lem:pulling}. Then $f$ is isometric on
$P$ and on $Q$. All lines in $P$ and $Q$ oriented towards $\hat a$ have parallel
images with the same orientation, by the construction of $f$. The restrictions of $f$ to
$P$ and $Q$ induce the same boundary map on $\geo P\cap\geo Q$.

For every marked flat $F_1$ in $P$, Lemma~\ref{lem:gap} gives a marked
flat $F_2$ in $Q$ (realize the sphere supplied by the lemma) with
\[
     \ol B_{s/3}(\hat a)\cap\tits F_1
          =\ol B_{s/3}(\hat a)\cap\tits F_2.
\]
The ideal spheres of $f(F_1)$ and $f(F_2)$ thus agree in a neighborhood
of the endpoint corresponding to $\hat a$. They also contain the
opposite pole. Every semicircle from the first pole to the second
is the union of an arbitrarily short initial arc and the unique
short Tits segment from its end to the opposite pole. Hence the
spheres coincide. As marked flats are $C$-dense in $P$ and parallel
$n$-flats have Hausdorff distance at most $\Lambda$, we obtain
\[
             |f(u),f(Q)|\leq C+\Lambda=C_1\qquad(u\in P).
\]
In particular $\geo f(K_P)\subset\geo f(Q)$. By
Lemma~\ref{lem:parallelcore}, projection onto $f(Q)$ is isometric on
$f(K_P)$. Consequently the map
\[
      \varphi=(f|_Q)^{-1}\circ\pi_{f(Q)}\circ f|_{K_P}
\]
is an isometric embedding satisfying $|\varphi(u),v|\leq|u,v|$ for
$u\in K_P$ and $v\in Q$.

\emph{Arbitrary endpoints.} Let $l$ be the line through $y=l(0)$
in $Q$ oriented towards $a'$. Choose a marked flat $F_1$ within
$C$ of $x$ and take $o\in F_1$ with $|x,o|\leq C$. Apply Lemma~\ref{lem:move} to $F_1,o$
with target $l(-i)$ and prescribed endpoint $a'$. It gives $\ga_i\in \Ga$ and an $n$-flat
with antipodes $a',\ga_i\hat a$ yielding
\[
       |\ga_i x,l(-i)|\leq2C,\qquad
       y_i\in Q_i:=P(a',\ga_i\hat a),\qquad |y_i,l(-i)|\leq C.
\]
The parallel sets $\ga_i P,Q_i$ have common negative endpoint $\ga_i\hat a$.
The preceding comparison with the boundary-minimal subset $\ga_i K_P$
and basepoints $\ga_i x,y_i$ gives, after composition with $\ga_i$,
isometric embeddings $\varphi_i:K_P\to Q_i$ satisfying
\[
 |\varphi_i(x),l(-i)|\leq|\ga_i x,y_i|+|y_i,l(-i)|\leq4C.
\]

For $u\in K_P$ let $l_{i,u}$ be the line in $Q_i$ oriented towards $a'$
with $l_{i,u}(-i)=\varphi_i(u)$. Contraction towards $a'$ yields
\[
        |l_{i,u}(t),l(t)|\leq4C+|x,u|\qquad(t\geq-i).
\]
The maps $u\mapsto l_{i,u}(0)$ are isometric embeddings, since they
are obtained from $\varphi_i$ by translation in the line factor of $Q_i$.
They send $x$ into the ball of radius $4C$ about $y$. Pass to a locally
uniform limit. By the displayed inequality, every limit line of the
$l_{i,u}$ is parallel to $l$. Thus the limit embedding takes values
in $Q$ and sends $x$ within $4C$ of $y$.

\end{proof}

\subsection{A limit estimate}

We record the following elementary packing argument from \cite{no3}.

\begin{lem}\label{lem:return-embedding}
Let $Y$ be a proper metric space and suppose that every point of $Y$
can be mapped into a fixed compact set $B\subset Y$ by an isometric
self-embedding of $Y$. Then every isometric self-embedding of $Y$
is surjective.
\end{lem}
\begin{proof}
Suppose an isometric self-embedding $f$ misses a point $p\in Y$.
Its image is closed, so $\delta=|p,f(Y)|>0$. Choose
$R>\max_{b\in B}|p,f(b)|$. Among all closed balls of radius $R$
centered at points of $B$, take one containing a $\delta$-separated
set of maximal cardinality. The maximum is finite by properness.
Apply $f$ to the center and the separated set, and add $p$.
The resulting set is still $\delta$-separated and is contained
in the closed ball of radius $R$ about the image of the center.
Returning the new center into $B$ by an isometric self-embedding
contradicts maximality.
\end{proof}

The preceding parallel-set comparison gives a uniform bound on how much the parallel
sets can enlarge in the limit. This will exclude ideal directions
arbitrarily close to a point of $M$ that fail to belong to one of
the corresponding parallel sets.

\begin{cor}\label{lem:limitparallel}
Let $c_i$ be oriented lines with $c_i(+\infty)\in M$, converging
locally uniformly to a line $c$. Then
\[
                \limsup_i |z,P(c_i)|\leq C_1\qquad(z\in P(c)).
\]
\end{cor}
\begin{proof}
Any limit of a convergent sequence $z_i\in P(c_i)$ belongs to $P(c)$.
Indeed, the lines through $z_i$ parallel to $c_i$ subconverge to
a line through the limit point parallel to $c$.

Put $P=P(c)$ and fix $x\in K_P$. By Lemma~\ref{lem:based}, there
are isometric embeddings $f_i:K_P\to P(c_i)$ with
$|f_i(x),c_i(0)|\leq 4C$. Every subsequence has a locally uniform
further limit $f:K_P\to P$, which is an isometric embedding.

By Lemma~\ref{lem:based} with $Q=P$ and projection to $K_P$,
every point of $K_P$ can be mapped to a fixed compact subset of
$K_P$ by an isometric self-embedding. Hence every isometric
self-embedding of $K_P$ is surjective by Lemma~\ref{lem:return-embedding}. In particular $\pi_{K_P}\circ f$
is an isometry onto $K_P$, by Lemma~\ref{lem:parallelcore}. The
distance from $f(K_P)$ to $K_P$ is constant, again by boundary
minimality and the projection assertion in that lemma. It follows
that $f(K_P)$ is at finite Hausdorff distance from $K_P$, hence has
ideal boundary $\geo P$. Thus $f(K_P)$ is $C_1$-dense in $P$ by
Lemma~\ref{lem:parallelcore}.

For $z\in P$, choose $u\in K_P$ with $|z,f(u)|\leq C_1$. Along
the convergent subsequence,
\[
                \limsup_i |z,P(c_i)|\leq\lim_i|z,f_i(u)|\leq C_1.
\]
This proves the claim.
\end{proof}

With the preceding limit estimate we can now adapt the argument
from \cite[Lemma~4.4]{higherI}.

\begin{proof}[Proof of Proposition~\ref{prop:local}]
Lemma~\ref{lem:gap} gives $\angle_T(a,m)\geq s$ for distinct $a,m\in M$.
It remains to show that $B_\beta(c(+\infty))\subset\tits P(c)$ for a uniform
$\beta>0$ and all lines $c$ with $c(+\infty)\in M$. Otherwise there exist lines $c_i$ with positive endpoints $a_i\in M$ and points
$\xi_i\notin\tits P(c_i)$ with $\angle_T(a_i,\xi_i)\to0$. Fix $R>C_1$ and let $b_i=c_i(0)$. The distance from the ray
$b_i\xi_i$ to $P(c_i)$ is unbounded, since otherwise
$\xi_i\in\tits P(c_i)$. Let $x_i$ be its first point at distance
$R$ from $P(c_i)$. By ray comparison,
\[
    R\leq|x_i,(b_i a_i)(|b_i,x_i|)|
                     \leq |b_i,x_i|\angle_T(a_i,\xi_i),
\]
so $|b_i,x_i|\to\infty$. Reparametrize the ray with time zero
at $x_i$. Replace $c_i$ by the parallel line through
$\pi_{P(c_i)}(x_i)$ with time zero at this point. Applying
elements of $\Ga$ we may keep these projections bounded. Pass
to locally uniform limits $c$ and $l$ of the resulting lines
and recentered rays, respectively.

The limit $l$ is a complete line and $l(+\infty)=c(+\infty)$ by
lower semicontinuity of the Tits angle. For each fixed $t\leq0$,
the points of the recentered rays at time $t$ have distance at
most $R$ from $P(c_i)$. Properness and closedness of parallelism
under locally uniform convergence give $|l(t),P(c)|\leq R$.
Hence $l(-\infty)\in\tits P(c)$. The only antipode in $\geo P(c)$
of the positive pole is the negative pole, so $l$ is parallel
to $c$. Corollary~\ref{lem:limitparallel}, applied to $l(0)$, gives
\[
                 R=\lim_i|l(0),P(c_i)|\leq C_1,
\]
a contradiction.
This proves the uniform inclusion \eqref{eq:common}.

Finally choose $\beta<\pi/2$, $a\in M$, $\xi\in B_\beta(a)$ and $x\in X$.
Extend the ray $xa$ backwards to a line $c$. By \eqref{eq:common},
$B_\beta(a)\subset\tits P(c)$, so the ray from $x$ towards $\xi$ lies in $P(c)$. The product structure, with $a$ a direction of the line factor,
gives $\angle_x(a,\xi)=\angle_T(a,\xi)$. Since the equality holds at every basepoint,
Lemma~\ref{lem:incompressible_pair} gives $\angle_T(Ta,T\xi)=\angle_T(a,\xi)$ for each
$T\in\EE$.
\end{proof}

\section{Full-dimensional chambers}\label{sec:chambers}

Starting with one finite trace, we use local incompressibility to
construct generating points in $K$ and deduce that every minimal
set has finite trace. This makes $K$ a full-dimensional spherical
polytope, whose facets will be used to complete the proof of
Theorem~\ref{thm:main}.

We keep the standing assumption \eqref{ass:no-antipodes} and the
choices $\Si,\rho_\Si,K,\rho_K,J$ from Section~\ref{sec:finite-trace}. For each minimal set $N$ with finite trace, fix
a radius $\beta(N)>0$ as in Proposition~\ref{prop:local}, so that the pair
$a,\xi$ is incompressible for $a\in N$ and $\xi\in B_{\beta(N)}(a)$.

\subsection{Successive circumcenters}

We construct generating points by taking successive circumcenters in polar
spheres, i.e.\ great subspheres orthogonal to the span of previously
chosen points, cf.\ \cite[Lemmas~26 and~28]{Ricks1}.
Interiors of spherical convex sets are taken in their ambient
top-dimensional round spheres and denoted by a superscript $\circ$.
Relative interiors are taken in the smallest great subsphere
containing the spherical convex set (or in the affine span for
Euclidean convex sets). We call a point extreme if it does not lie in the interior of a
nonconstant segment contained in the set. For a nonempty finite
set $B\subset\Si$ and $p\in\Si$ put
\[
       B(p)=\{b\in B:\ip{p}{b}=f_B(p)\}.
\]
Thus $B(p)$ consists of the farthest points of $B$ from $p$.
The circumcenters of $B$ relative to a great subsphere $S\subset\Si$
are the maxima of $f_B|_S$.

Suppose that $f_B<0$ on $S$ and put $L=\spn S$. Then
$P=\conv(\pr_L B)$ contains zero in its interior relative to $L$.
The largest ball in $P$ centered at the origin has radius
$r=-\max_{p\in S} f_B(p)>0$. If $p$ maximizes $f_B|_S$, then $-rp$
is a boundary point of $P$ and belongs to the hyperplane
$\{v\in L:\ip{p}{v}=-r\}$. This hyperplane is the only supporting
hyperplane of the ball at $-rp$. Consequently $-rp$ lies in the
relative interior of a facet of $P$, namely
$\conv(\pr_L B(p))$. (If $\dim L=1$, the facets are the endpoints.)
In particular there are only finitely many choices of $p$.
The orthogonal projection of this facet to $L\cap p^\perp$
contains zero in its relative interior. Thus
\begin{equation}\label{eq:polar}
             f_{B(p)}(u)<0\qquad(u\in S,\ u\perp p).
\end{equation}

\begin{lem}\label{lem:flags}
There exist points $p_1,\ldots,p_n\in K$ generating $\Si$ as a round
sphere, whose minimal sets have finite trace. In particular $K$
has nonempty interior, there are finitely many charts into $\Si$,
and every minimal set has finite trace.
\end{lem}
\begin{proof}
Choose a minimal set $M$ with finite trace $A$ by
Proposition~\ref{prop:finite} and put $f=f_A$. By \eqref{eq:trace},
$|p,M|_H=\max_{a\in A}|p,a|_T$ for $p\in\Si$. Thus $f<0$ on $\Si$
by \eqref{eq:radius}. Since $|Tp,M|_H\leq|p,M|_H$ for $T\in\EE$,
\begin{equation}\label{eq:fmonotone}
                       f(Tp)\geq f(p)\qquad(T\in\EE,\ T\Si\subset\Si).
\end{equation}

\emph{The dynamical observation.} Call a family of tuples in $\Si$
invariant if it is mapped into itself by every limit operator taking
$\Si$ into itself. In a finite nonempty invariant family, the tuples
consisting of minimal points form a nonempty invariant subfamily.
Indeed, applying $\rho_K$ to any tuple gives such a tuple, and limit
operators preserve minimal sets. For each entry $p$ of such a tuple,
$M_p\cap\Si$ is finite. Every point of this trace is the image of
$p$ under a limit operator postcomposed with $\rho_\Si$, and therefore
occurs in the same position in one of the finitely many tuples.

\emph{Construction of the generating points.} We construct by induction
a finite nonempty invariant family of tuples $(p_1,\ldots,p_j)$ of
linearly independent minimal points. Let $\Si_j$ be the round
$(j-1)$-sphere generated by the tuple and let
\[
       S_j=\Si\cap(\spn\{p_1,\ldots,p_j\})^\perp
\]
be its polar sphere. We require
\begin{equation}\label{eq:flag-properties}
          f_{A(p_j)}(u)<0\qquad(u\in S_j).
\end{equation}
In addition, we require $|p_i,p_k|_T<\beta(M_{p_i})$ for $i<k$.
This ensures that all pairwise distances of the tuple are preserved
by limit operators.

For $j=1$ take the minimal points among the maxima of $f$ on $\Si$.
The set of maxima is finite by the spherical observation and invariant
by \eqref{eq:fmonotone}. The dynamical observation and \eqref{eq:polar}
give the required properties.

Suppose $j<n$. For each tuple consider all extensions by a point
\[
                 q=\frac{p_j+tu}{\sqrt{1+t^2}},\qquad u\in S_j.
\]
Choose $t>0$ the same for all tuples and sufficiently small that
\[
     |p_i,q|_T<\beta(M_{p_i})\quad(1\leq i\leq j),\qquad
     A(q)\subset A(p_j).
\]
This is possible since the distance bounds are strict, the family
and $A$ are finite, and $q\to p_j$ uniformly in $u$ as $t\downarrow0$.
Every such $q$ lies outside $\Si_j$.

For a fixed tuple, the inclusion $A(q)\subset A(p_j)$ gives
\[
             f(q)=\frac{f(p_j)+t f_{A(p_j)}(u)}{\sqrt{1+t^2}}.
\]
Thus $f(q)$ is maximal precisely when $u$ is a circumcenter of
$A(p_j)$ relative to $S_j$. By \eqref{eq:flag-properties} and the spherical observation there are
only finitely many such directions. Moreover, $A(q)$ consists of the
farthest points of $A(p_j)$ from $u$. Since the new polar sphere is
$S_{j+1}=S_j\cap u^\perp$, \eqref{eq:polar} gives
\[
                   f_{A(q)}(v)<0\qquad(v\in S_{j+1})
\]
for each maximizing extension.

To make the choice invariant, observe that the family of all candidate
extensions is invariant. Indeed, a limit operator taking $\Si$ into
itself preserves the pairwise distances of each extended tuple by
Proposition~\ref{prop:local}. It therefore preserves the scalar
products, and the condition on $q$ is equivalent to
\[
        \ip{p_i}{q}=\frac{\ip{p_i}{p_j}}{\sqrt{1+t^2}}
                          \qquad(1\leq i\leq j).
\]
Now retain the extensions maximizing $f(q)$ over the entire family.
Each maximizes $f(q)$ for its own tuple, so there are only finitely
many and they satisfy the required polar inequality. They form a
nonempty invariant family by \eqref{eq:fmonotone}. Keeping only the
tuples consisting of minimal points completes the induction by the
dynamical observation.

For $j=n$, apply $\rho_K$ to one tuple. Its entries lie in $K$, and their
pairwise distances are preserved. Since they generate $\Si$, spherical
convexity of $K$ implies $K^\circ\ne\emptyset$. A chart into $\Si$
is determined by their images, each belonging to its finite trace.
Thus there are finitely many such charts. Every minimal set meets $K$,
and for $z\in K$ its trace is $M_z\cap\Si=\{hz:h\text{ a chart into }\Si\}$
by \eqref{eq:chart}, so every minimal set has finite trace.
\end{proof}

\subsection{Chambers and frames}

\begin{lem}\label{lem:polytope}
The set $K$ is a spherical polytope, i.e.\ the spherical convex
hull of finitely many points in an open hemisphere.
\end{lem}
\begin{proof}
Fix $p\in K$. By Proposition~\ref{prop:local} and
Lemma~\ref{lem:flags}, there exists $0<\beta<\pi/2$
such that $\rho_K$ preserves distances from $p$
on $B_\beta(p)\cap\Si$.

Let $q\in K\cap B_\beta(p)$ be distinct from $p$.
Extend the segment $pq$ beyond $q$ to a point
$z\in B_\beta(p)\cap\Si$. Since $\rho_K$ fixes $p,q$
and is $1$-Lipschitz, we have
\[
    |p,\rho_K z|_T=|p,z|_T
    =|p,q|_T+|q,z|_T
    \geq |p,q|_T+|q,\rho_K z|_T.
\]
The triangle inequality gives equality throughout. Hence $q$
lies in the interior of the segment $p\rho_K z$ and is therefore
not an extreme point of $K$.

Consequently, the extreme points of $K$ have no accumulation
point in $K$. By compactness, there are only finitely many.
Since $K$ is contained in an open hemisphere, it is the
spherical convex hull of its extreme points.
\end{proof}

\begin{lem}\label{lem:incompressible_flat}
Let $U\subset\tits X$ be incompressible and isometric to a closed
spherically convex subset with nonempty interior in a round
$(n-1)$-sphere; let $U^\circ$ denote its spherical interior.
Then every line with an endpoint in $U^\circ$
lies in an $n$-flat $F$ with $U\subset\tits F$, and every round $(n-1)$-sphere
through a point of $U^\circ$ contains $U$.
\end{lem}
\begin{proof}
By Lemma~\ref{lem:incompressible_pair} and comparison, all
comparison angles for pairs of rays from the same point towards
$U$ equal their Tits angles. Hence the rays from any point towards
$U$ form a convex subset isometric to the Euclidean cone over $U$.
If $c$ points towards $p\in U^\circ$, the cones with vertices $c(-i)$
are nested: the vertex of each smaller cone lies on the interior
ray of the larger one in direction $p$, and the rays towards $U$
from that vertex remain in the larger cone. Choose $0<\delta<\pi/2$ such that the spherical $\delta$-ball about $p$
in the model sphere for $U$ is contained in $U$. In Euclidean
coordinates, the cone based at $c(-i)$ contains the ball of radius
$i\sin\delta$ about $c(0)$. Aligning the coordinates of the nested
cones by the Euclidean isometries extending their isometries on
the smaller full-dimensional cones, we see that their union is
an $n$-flat $F$ containing $c$ with $U\subset\tits F$.

Apply this to each line parallel to $c$. The resulting $n$-flats have the same
ideal sphere: they contain the same spherical neighborhood of $p$ in $U$ and
the other endpoint $c(-\infty)$, so the semicircles joining these endpoints
coincide by uniqueness of short Tits segments. Thus $P(c)$ is covered by parallel $n$-flats whose ideal boundaries
contain $U$; it lies within distance $\Lambda$ of any one of them.

Now suppose $\si$ is a round $(n-1)$-sphere containing $p\in U^\circ$.
Realize $\si$ by an $n$-flat and choose $c$ in that flat pointing
towards $p$. The flat lies in $P(c)$, hence at bounded distance
from an $n$-flat containing $U$ at infinity. Its ideal sphere must equal the
ideal sphere of the latter flat and therefore contains $U$.
\end{proof}

Every chamber $h(K)$ is incompressible, since the composition of a
chart with a limit operator is again a chart. By
Lemma~\ref{lem:incompressible_flat}, every top-dimensional round sphere
through an interior point of $h(K)$ contains $h(K)$, and each such point
lies in a top-dimensional round sphere.

A \emph{frame} is an isometric embedding $h:\Si\to\tits X$ whose
restriction to $K$ is a chart. In particular, its image is a
top-dimensional round sphere, and $h(K)$ is its chamber. Since $K$ has
nonempty interior in $\Si$, for every chart $g$ and top-dimensional round sphere $\si$ containing
$g(K)$, there is a unique frame $h$ with $h|_K=g$ and $h(\Si)=\si$.
There are finitely many frames with any given image sphere:
by Proposition~\ref{prop:local}, each of the generating points
$p_1,\ldots,p_n$ from Lemma~\ref{lem:flags} belongs to a minimal set
uniformly separated in the Tits angle. Its possible images under a
frame belong to the same minimal set and to the given compact sphere.
Thus each generating point has only finitely many possible images.

\section{Singular spheres and reflections}\label{sec:singular-spheres}

We show that the supporting great spheres of the facets of $K$ are
singular in the sense of \cite{higherI,higherII,ideal} and use the
three hemispheres along a singular sphere to show that all facet
reflections preserve the family of frames. The reflected chambers
cover $\Si$, contradicting the absence of antipodal minimal points
and completing the proof of Theorem~\ref{thm:main}.

We keep the chambers and frames constructed in Section~\ref{sec:chambers}. Identify $\Si$
with the unit sphere in $\R^n$. A face of $K$ is its intersection with the boundary of a closed
hemisphere containing $K$. For each facet (a face of codimension
one), let $E$ be its supporting great sphere, $H_E$ the closed
hemisphere containing $K$, and $s_E$ the spherical isometry given
by orthogonal reflection in $\spn E$. We refer to such a sphere
$E$ as a facet wall. Thus $K=\bigcap_E H_E$.

Recall that a round hypersphere $E'$ in a top-dimensional round sphere
$\si$ is called {\em singular} if, writing $\si=H_1\cup H_2$ as the
union of closed hemispheres with common boundary $E'$, there exists
a round hemisphere $H_3$ such that $H_3\cap\si=\partial H_3=E'$
and both $H_1\cup H_3$ and $H_2\cup H_3$ are round spheres;
cf.\ \cite[Section~5.1]{higherII} and \cite[Definition~3.5]{ideal}.

\begin{lem}\label{lem:singular}
For every frame $h$ and every supporting great sphere $E$ of a facet
of $K$, the hypersphere $hE$ is singular in $h\Si$.
\end{lem}
\begin{proof}
Write $h\Si=H_1\cup H_2$ for the decomposition along $hE$, where
$H_1=hH_E$. Choose $p$ in the relative interior of the facet of $K$
contained in $E$. Let $\beta>0$ be as in Proposition~\ref{prop:local}
for $M_p$ and choose $\eta\in H_2^\circ$ with
$|hp,\eta|_T<t<\min\{\beta,\pi/2\}$.

Since $\rho_K(hK)=K$, there is $x_0\in K$ with
$\rho_K(hx_0)=\rho_K\eta$. As $\eta\notin hK$, the Tits angle between
$hx_0$ and $\eta$ is strictly decreased by $\rho_K$. By continuity,
the same holds for some $x\in K^\circ$ in place of $x_0$.
By Lemma~\ref{lem:incompressible_pair} there is a basepoint at which
the angle between $hx$ and $\eta$ is strictly less than their Tits angle.
Extend the ray from this basepoint towards $hx$ to a line.
Lemma~\ref{lem:incompressible_flat} yields an $n$-flat containing this
line and whose ideal sphere $\si_1$ contains $hK$. Then $\eta\notin\si_1$.

For $\zeta\in\si_1$ with $|hp,\zeta|_T=t$,
Proposition~\ref{prop:local} and Lemma~\ref{lem:incompressible_pair}
give $|\zeta,h(-p)|_T=\pi-t$. By Lemma~\ref{lem:sphere_extension}
there is a round sphere $\si_2$ containing $hp,h(-p)$ such that
\[
       \ol B_t(hp)\cap\si_2=\ol B_t(hp)\cap\si_1.
\]
Every semicircle in $h\Si$ from $hp$ to $h(-p)$ entering $H_1^\circ$
has an initial arc in $hK$. This arc belongs to $\si_2$, and the
remaining arc does as well by uniqueness of short Tits segments.
By taking closures, we obtain $H_1\subset\si_2$.

Let $H_3$ be the complementary hemisphere of $H_1$ in $\si_2$.
Since $\eta\notin\si_1$ and $|hp,\eta|_T<t$, we have $\eta\notin\si_2$.
In particular $H_3\ne H_2$. By the Lune Lemma
\cite[Lemma~2.12]{ideal}, either $H_2\cup H_3$ is a round sphere or
$H_2$ and $H_3$ span a spherical lune of dimension $n$.
The latter is impossible by the dimension of $\tits X$.
Thus $H_3\cap h\Si=hE$ and $hE$ is singular.
\end{proof}

We record a consequence of Lemma~\ref{lem:incompressible_flat}.
Let $H_1,H_2,H_3$ be three hemispheres as in the definition of a
singular hypersphere. If a chamber $C\subset H_1\cup H_2$ meets
$H_2^\circ$, then it contains an interior point in $H_2^\circ$
by convexity and full-dimensionality. At this point
Lemma~\ref{lem:incompressible_flat} implies $C\subset H_2\cup H_3$.
Thus $C\subset H_2$.

\subsection{Universal symmetries}

Consider the set of isometries of $\Si$ preserving all frames under
precomposition:
\[
    W=\{g\in\Isom(\Si):hg\text{ is a frame for every frame }h\}.
\]
The identity lies in $W$, and $W$ is closed under composition. Since the
inclusion is a frame, $W$ is contained in the finite set of frames onto
$\Si$ and hence is a finite group.

\begin{lem}\label{lem:Wfixed}
For all $x,y\in K$ we have
\[
                     \max_{g\in W}|x,gy|_T=|x,M_y|_H .
\]
In particular, the group $W$ has no fixed point in $K$.
\end{lem}
\begin{proof}
Let $\mathcal H$ denote the finite set of frames onto $\Si$.
By \eqref{eq:trace} and \eqref{eq:chart},
\[
                     \max_{g\in\mathcal H}|x,gy|_T=|x,M_y|_H
                                  \qquad(x,y\in K).
\]
For each $g\in\mathcal H$, the set in $K^\circ\times K^\circ$
where it realizes this maximum is relatively closed. These sets
cover $K^\circ\times K^\circ$, so the union of their interiors
is dense. We show that if $g$ realizes the maximum on a nonempty
open product $U\times V\subset K^\circ\times K^\circ$, then $g\in W$.

Fix $y\in V$ and put $q=-gy$. For an arbitrary frame $k$, put
$B=\ol{k^{-1}(\Ant(M_y))}\subset\Si$. Taking the supremum of \eqref{eq:antipode} over the points of $M_y$
and using that distances to a set and its closure agree gives
\[
    \pi-|kz,M_y|_H=|z,B|_T\qquad(z\in\Si).
\]
For $z\in U$, minimality gives $|kz,M_y|_H=|z,M_y|_H=|z,gy|_T$,
hence $|z,B|_T=|z,q|_T$. We claim that $q\in B$. Choose a nearest point
$b\in B$ to a point $z_0\in U$. Then the linear function
$z\mapsto\langle z,b-q\rangle$ is nonpositive on $U$ and vanishes at $z_0$.
As $U$ is open in the sphere, this implies $b=q$. In particular,
$|kq,M_y|_H=\pi$ for every frame $k$.

Now fix a frame $h$ and pull from $hgy$ in a flat with ideal sphere $h\Si$.
By Lemma~\ref{lem:pulling}, the resulting limit operator $T$
is isometric on $h\Si$, so $k=Th$ is again a frame and $kq$ is dual to $hgy$.
Since $|kq,M_y|_H=\pi$, \eqref{eq:max} gives $hgy\in M_y$.
As $y\in K^\circ$, Lemma~\ref{lem:incompressible_flat}
allows us to extend a chart taking $y$ to $hgy$ to a frame onto $h\Si$.
The closed coincidence sets of $hg$ with the finitely many frames onto
$h\Si$ thus cover $V$. One has nonempty interior, so the corresponding
frame equals $hg$. As $h$ was arbitrary, $g\in W$.
This proves the asserted identity on a dense subset of
$K^\circ\times K^\circ$, and hence on $K\times K$ by continuity
of the two finite maxima. If $p\in K$ were fixed by $W$, we would
obtain $|p,M_p|_H=0$, contradicting \eqref{eq:radius}.
\end{proof}

\subsection{Facet reflections}

In \cite[Lemma~5.15]{higherII} and \cite[Lemma~3.6]{ideal}, singular
spheres give rise to symmetries of submetries whose fibers are symmetric.
Here we use the three hemispheres along a singular hypersphere to
produce symmetries of the family of frames instead.

\begin{lem}\label{lem:reflection}
For each facet-supporting great sphere $E$,
\[
       s_E\notin W\quad\Longrightarrow\quad WK\subset H_E.
\]
\end{lem}
\begin{proof}
Suppose $gK\not\subset H_E$ for some $g\in W$. By
Lemma~\ref{lem:singular} and the observation following it,
$gK\subset s_EH_E$.

Let $h$ be any frame and write $H_1=hH_E$ and $H_2=h(s_EH_E)$.
Choose the third hemisphere $H_3$ at $hE$ by
Lemma~\ref{lem:singular}. Let $h'$ map $\Si$ isometrically onto
$H_1\cup H_3$, agreeing with $h$ on $H_E$. It is a frame, so $h'g$
is a frame. Let $h''$ map $\Si$ isometrically onto $H_2\cup H_3$,
agreeing with $h'$ on $s_EH_E$. Since $gK\subset s_EH_E$,
the maps $h''g$ and $h'g$ agree on $K$, hence $h''g$ is a frame.
As $g^{-1}\in W$, $h''$ is a frame. It agrees with $hs_E$ on
$H_E$, so $hs_E$ is a frame. As $h$ was arbitrary, $s_E\in W$.
\end{proof}

\begin{proof}[Proof of Theorem~\ref{thm:main}]
Fix $x\in K^\circ$ and put $a=\sum_{g\in W}gx\in\R^n$. For each facet
wall $E$, let $\nu_E$ be its inward unit normal. If $s_E\in W$, then
$\langle a,\nu_E\rangle=0$ by reflection invariance. Otherwise
$\langle a,\nu_E\rangle>0$ by Lemma~\ref{lem:reflection}, since
$WK\subset H_E$ and $x\in H_E^\circ$.

If any facet reflection were missing from $W$, then $a\ne0$ and
$p=a/|a|\in\bigcap_E H_E=K$. As $p$ is fixed by $W$,
this contradicts Lemma~\ref{lem:Wfixed}. Thus every facet reflection
belongs to $W$.

Given $z\in\Si$, choose $g\in W$ minimizing $|z,gx|_T$.
If $z\notin gK$, there is a facet wall $E$ such that $z\notin gH_E$.
Reflection in $gE$ moves $gx$ strictly closer to $z$, contradicting the
choice of $g$ since $gs_E\in W$. Therefore $WK=\Si$. Every point of $WK$
is minimal, so $\Si$ contains antipodal minimal points, contradicting
\eqref{ass:no-antipodes}.
\end{proof}

\section{Euclidean sections}\label{sec:euclidean-sections}

We turn to the proof of Theorem~\ref{prop:rr-minimal}. Suppose, by
way of contradiction, that $X$ is a non-Euclidean cocompact Hadamard
space in which every line bounds a flat half-plane and that
$G=\Isom(X)$ acts minimally on $\geo X$. We use the notation of
Sections~\ref{sec:preliminaries} and~\ref{sec:recurrent-flats} for
this group $G$. In particular, $n$ denotes the largest dimension of
a flat in $X$. By recentering arbitrarily large discs in a flat
half-plane and taking a limit we see that $n\geq2$.

We need two consequences of minimality. First, we can move the ideal boundary of
any $n$-flat into an arbitrarily small cone neighborhood of a given
ideal point. Secondly, we obtain for each ideal point a $1$-Lipschitz
map to a Euclidean space which preserves distances on certain flats
having that point at infinity. To compare these two consequences
of minimality we will need to find many of these flats inside a
single $n$-flat.

\subsection{Collapse at infinity}

\begin{lem}\label{lem:rr-collapse}
For every Tits compact subset $A\subset\geo X$ and every $\eta\in\geo X$
there are $g_i\in G$ such that $g_i|_A\to\eta$ uniformly in the
cone topology.
\end{lem}
\begin{proof}
Choose a minimal $n$-flat with ideal boundary $\Si$ and let
$K\subset\Si$, $\rho_K$ and $J$ be as in
Lemma~\ref{lem:minimal-image}. Since $M_x=\geo X$ for every $x\in K$,
\eqref{eq:chart} gives $Jx=K$. Thus $J$ acts transitively on $K$.

Suppose that $K$ contains antipodes $p,q$. Given $\xi\in\geo X$,
choose $T\in\EE$ with $Tp=\xi$ and put $\zeta=Tq$. The pair
$\xi,\zeta$ is again incompressible and antipodal. For every
$\hat\xi\in\Ant(\xi)$, Lemma~\ref{lem:incompressible_pair} gives
\[
  \pi=\angle_T(\xi,\zeta)+\angle_T(\zeta,\hat\xi)
     =\pi+\angle_T(\zeta,\hat\xi).
\]
Thus every ideal point has a unique antipode. By \eqref{eq:antipode},
$\geo X=\Si$. Geodesic completeness implies that the chosen flat
is all of $X$, a contradiction.

It follows that $K$ contains no antipodes. By
Section~\ref{sec:recurrent-flats}, $J$ has a fixed point in $K$.
Transitivity now implies that $K$ consists of a single point.
Apply Lemma~\ref{lem:simultaneous-collapse} to $M=\geo X$.
\end{proof}

\subsection{A recurrent line}
By Section~\ref{sec:dynamics}, each $\Dual(\xi)$ is nonempty,
closed and $G$-invariant. Minimality implies $\Dual(\xi)=\geo X$
for every $\xi\in\geo X$, so $G$ satisfies the duality condition.

By \cite[Main Theorem, Corollary~3 and Lemma~4]{OR}, there is an
integer $r$ such that the recurrent lines whose parallel sets
are $r$-flats form a dense subset of the space of lines.
By properness and passage to limits, every line lies in an $r$-flat.

Fix one such recurrent line $c$ and write $F_*=P(c)$. A flat
half-plane bounded by $c$ is foliated by lines parallel to $c$,
hence lies in $F_*$. Thus $2\leq r\leq n$. Identify $F_*$ with
$\R^r$ so that $c(t)=te_1$, where $e_1,\ldots,e_r$ is the standard
orthonormal basis. Put $o=c(0)$ and $\eta=c(+\infty)$.

Choose $t_i\to\infty$ and $g_i\in G$ with
$g_i c(t_i+\cdot)\to c$ locally uniformly. Pulling from $\eta$ as
in Lemma~\ref{lem:pulling} gives, after passing to a subsequence,
a $1$-Lipschitz map
\[
 Q:X\longrightarrow F_*,\qquad
 Q(x)=\lim_{i\to\infty}g_i\big((x\eta)(t_i)\big).
\]
By Lemma~\ref{lem:pulling}, $Q$ restricts to an isometric
embedding on every flat having $\eta$ at infinity.

\subsection{Euclidean sections}
We retain the following property of $Q$ when passing from $\eta$
to arbitrary ideal points. For $\xi\in\geo X$ denote by
$\mathcal Q_\xi$ the family of $1$-Lipschitz maps $Q:X\to\R^r$
such that every line ending at $\xi$ lies in an $r$-flat on which
$Q$ restricts to an isometry onto $\R^r$. We call such a flat a
\emph{section} of $Q$. The map constructed above belongs to
$\mathcal Q_\eta$, since every line lies in an $r$-flat.

For $Q\in\mathcal Q_\xi$ all rays towards $\xi$ map to Euclidean
rays with the same direction. Indeed, each ray extends to a line
and hence lies in a section, and any two of the rays stay at bounded
distance from one another. In particular, for all $x,y\in X$,
\begin{equation}\label{eq:rr-ray-difference}
 Q((x\xi)(t))-Q((y\xi)(t))=Q(x)-Q(y)\qquad(t\geq0).
\end{equation}

\begin{lem}\label{lem:rr-sections}
The family of pairs $(\xi,Q)$ with $Q\in\mathcal Q_\xi$ and $Q(o)=0$
is compact for cone convergence of the endpoints and locally
uniform convergence of the maps. It projects onto $\geo X$. Every
$Q\in\mathcal Q_\eta$ restricts to an isometry on $F_*$.
\end{lem}
\begin{proof}
By Arzel\`a--Ascoli it suffices for compactness to check that the
condition on sections is closed. Let $\xi_i\to\xi$ and $Q_i\to Q$
locally uniformly, with $Q_i\in\mathcal Q_{\xi_i}$. Fix a line $d$
ending at $\xi$. By \cite[Lemma~17]{OR}, after passing to a
subsequence we can approximate $d$ by lines $d_i$ ending at $\xi_i$.
Parametrize a section of $Q_i$ through $d_i$ by an isometric
embedding $s_i:\R^r\to X$ with first axis $d_i$. Passing to a
further subsequence we obtain a limit $s$ with first axis $d$.
Since the Euclidean isometries $Q_i s_i$ converge to $Qs$, the
image of $s$ is a section of $Q$ through $d$.

The projection of this compact family to $\geo X$ contains $\eta$.
It is $G$-invariant, since for $g\in G$ and $Q\in\mathcal Q_\xi$
the map $Q\circ g^{-1}-Q(g^{-1}o)$ belongs to $\mathcal Q_{g\xi}$.
Minimality gives surjectivity. Finally, for $Q\in\mathcal Q_\eta$
a section through $c$ lies in $P(c)=F_*$. Both flats have dimension
$r$, so this section equals $F_*$.
\end{proof}

We next find an $n$-flat $F$ which, for suitable $\xi\in\tits F$,
contains a section of every $Q\in\mathcal Q_\xi$. We do not need
to know whether $r=n$.

\section{Rays asymptotic to a flat}\label{sec:rr-rays}

Let $F$ be an $n$-flat and $\xi\in\tits F$. A ray $x\xi$ stays
at bounded distance from $F$, but the bound may depend on $x$.
We seek directions $\xi$ for which the limiting distance to $F$
is bounded independently of $x$. We will use this uniformity in
Section~\ref{sec:rr-lift} to show that certain Euclidean sections
lie in $F$.

The argument in this section is independent of the action at
infinity. Let $X$ be a proper cocompact CAT(0) space of largest
flat dimension $n\geq2$ and put $G=\Isom(X)$. By \eqref{eq:width}
there is a constant $\Lambda$ bounding the distance between any two
parallel $n$-flats. Put $a=\Lambda+2$.

Let $f:\R^n\to X$ be an isometric embedding with image $F$. For
$0\ne v\in\R^n$ denote the endpoint of $t\mapsto f(tv)$,
$t\geq0$, by $\xi_v$. We write
\[
        R_x(v)=(x\xi_v)(|v|),\qquad R_x(0)=x .
\]
Thus $R_{f(z)}(v)=f(z+v)$. By \eqref{eq:asymptotic} and the cone
comparison in Section~\ref{sec:ideal-boundary}, the map
$(x,v)\mapsto R_x(v)$ is $1$-Lipschitz in each variable.

\begin{prop}\label{prop:rr-rays}
Let $X$ be a proper cocompact CAT(0) space of largest flat dimension
$n\geq2$ and let $a=\Lambda+2$ as above. There exist an isometric
embedding $f:\R^n\to X$, an open ball $U\subset\{v:1<|v|<2\}$ and
a subset $E\subset U$ with $\mathcal H^{n-1}(E)=0$ such that
\[
       \lim_{t\to\infty}|R_x(tv),F|<a
                \qquad\text{for all }v\in U\setminus E,\ x\in X .
\]
\end{prop}

We first consider complete lines parallel to lines in $F$ and at
distance at least $a$ from $F$. For a suitable $f$ their directions
lie in finitely many hyperplanes and countably many subspaces of
codimension at least two. We can avoid the hyperplanes by choosing
$U$ and include the remaining subspaces in the exceptional set.

Now suppose a ray towards $\xi_v$ stays at distance at least $a$
from $F$. We could recenter farther and farther along the ray and
pass to a limit. This would give a line parallel to a line in a
limiting flat, which may differ from $F$. To keep $F$ fixed we
will find rays starting near $f(-kv)$ for arbitrarily large $k$.
A counting argument will allow us to do this outside a set of
$\mathcal H^{n-1}$-measure zero. We need this bound on the
exceptional set in Section~\ref{sec:rr-lift} in order to find
a line avoiding its image under a Lipschitz map.

\subsection{An intersection of balls}
For $x\in X$, the possible values at $x$ of a $1$-Lipschitz
extension of $f^{-1}$ to $F\cup\{x\}$ form the set
\[
              C_x=\bigcap_{z\in\R^n}\ol B_{|x,f(z)|}(z).
\]
Writing $\rho=f^{-1}\circ\pi_F$, we have
\[
              \rho(x)\in C_x\subset\ol B_{|x,F|}(\rho(x)).
\]
Since $\rho$ is $1$-Lipschitz, $\rho(x)\in C_x$.
Taking $z=\rho(x)$ in the definition of $C_x$ gives the inclusion
in the ball. In particular $C_x$ is a nonempty compact convex set.
We will use its widths to detect parallel lines and its supporting
hyperplanes to estimate differences of Busemann functions.

Fix $v\ne0$. As we move $x$ towards $\xi_v$, we translate the
origin in $F$ by the same amount. In these coordinates the sets
of admissible values decrease. Indeed, for $t\geq0$,
\[
   |R_x(tv),f(z+tv)|\leq |x,f(z)|,
   \qquad C_{R_x(tv)}-tv\subset C_x.
\]
Applying the inclusion with starting point $R_x(sv)$ gives
$C_{R_x(tv)}-tv\subset C_{R_x(sv)}-sv$ for $0\leq s\leq t$. Put
\[
 C_x[v]=\bigcap_{t\geq0}\big(C_{R_x(tv)}-tv\big),\qquad
 \ell_x(v)=-|v|b_{\xi_v,f(0)}(x).
\]
By compactness $C_x[v]$ is nonempty. These sets vary upper
semicontinuously in $v$, i.e.\ every open neighborhood of $C_x[v]$
contains $C_x[w]$ for all $w$ sufficiently close to $v$. Indeed,
they lie in the compact set $C_x$, and for each fixed $t$ the
condition $p+tv\in C_{R_x(tv)}$ is closed in $(v,p)$.

The points of $C_x[v]$ minimize the scalar product with $v$ on
$C_x$. More precisely, for $p\in C_x[v]$ and $q\in C_x$ we have
\begin{equation}\label{eq:rr-support}
               \ip{p}{v}=\ell_x(v)\leq\ip{q}{v}.
\end{equation}
In fact, $q\in C_x$ and $p+tv\in C_{R_x(tv)}$ give, respectively,
\[
        |q-tv|\leq |x,f(tv)|,\qquad
        |p+tv|\leq |R_x(tv),f(0)|.
\]
Subtract $t|v|$ in each inequality and let $t\to\infty$. We obtain
\[
 -\frac{\ip{q}{v}}{|v|}\leq b_{\xi_v,f(0)}(x),\qquad
  \frac{\ip{p}{v}}{|v|}\leq b_{\xi_v,x}(f(0))=-b_{\xi_v,f(0)}(x).
\]
Since $p$ itself belongs to $C_x$, this proves \eqref{eq:rr-support}.
In particular, extending $\ell_x$ by $0$ at the origin we have
$\ell_x(v)=\min_{q\in C_x}\ip{q}{v}$ on $\R^n$. Thus $\ell_x$ is
Lipschitz, being the minimum of linear forms of bounded norm.

\subsection{Parallel lines}
The directions in which $C_x$ has width zero form the linear
subspace
\[
 L_x=(C_x-C_x)^\perp
     =\{v\in\R^n:\ip{p}{v}=\ip{q}{v}\text{ for all }p,q\in C_x\}.
\]
These are precisely the directions of the lines in $F$ which
admit a parallel line through $x$. Indeed, for $v\ne0$ we have
\begin{equation}\label{eq:rr-parallel}
 v\in L_x \quad\Longleftrightarrow\quad
 \ell_x(v)+\ell_x(-v)=0 \quad\Longleftrightarrow\quad
 x\in P(f(\R v)).
\end{equation}
The first equivalence follows from \eqref{eq:rr-support} by
comparing the minimum and maximum of $\ip{\cdot}{v}$ on $C_x$.
For the second, the sum of the Busemann functions at $\xi_v$ and
$\xi_{-v}$ based at $f(0)$ is nonnegative by the triangle inequality.
If the sum vanishes at $x$, then along the ray from $x$ to either
endpoint the other Busemann function must increase at unit speed.
It follows that the two rays concatenate to a line, since a
$1$-Lipschitz function realizes distances across their common
initial point. The converse follows from the flat strip theorem
\cite[Lemma~2.3.5]{KL}.

For $0\ne v\in L_x$ we can therefore move from $x$ to $R_x(v)$
and back in the opposite direction. Applying the nesting property
in both directions gives
\[
       C_{R_x(v)}=C_x+v,\qquad L_{R_x(v)}=L_x.
\]
On $P(f(\R v))$ the map $x\mapsto R_x(v)$ is translation in the
line factor. It preserves $F$ and acts there by translation by $v$.
Consequently it preserves distances between points in this parallel
set and satisfies $\rho(R_x(v))=\rho(x)+v$.

If $L_x=\R^n$, this last identity holds for all $v$. For $v,w\in\R^n$
we then have
\[
 |v-w|=|\rho(R_x(v))-\rho(R_x(w))|
           \leq |R_x(v),R_x(w)|\leq |v-w|.
\]
Thus $R_x$ parametrizes an $n$-flat through $x$, parallel to $F$
since $|R_x(v),f(v)|\leq |x,f(0)|$ for every $v$. By \eqref{eq:width},
\begin{equation}\label{eq:rr-full}
                     L_x=\R^n\ \Longrightarrow\ |x,F|\leq\Lambda .
\end{equation}

The following observation allows us to combine parallel directions.
For a linear subspace $V\subset\R^n$ put $P_V=\{x:V\subset L_x\}$.
By \eqref{eq:rr-parallel}, $P_V$ is the intersection of the parallel
sets $P(f(\R v))$ over all $0\ne v\in V$, with $P_{\{0\}}=X$.
In particular $P_V$ is closed, convex and contains $F$. Projecting
$x$ to $P_V$ decreases its distance to each point of $F$. Thus
every admissible value at $\pi_{P_V}x$ is admissible at $x$.
Taking orthogonal complements of the spaces spanned by differences,
and using $V\subset L_{\pi_{P_V}x}$, we obtain
\begin{equation}\label{eq:rr-increase}
 C_{\pi_{P_V}x}\subset C_x,\qquad L_{\pi_{P_V}x}\supset L_x+V .
\end{equation}

\begin{lem}\label{lem:rr-countable}
For fixed $f$ and $x$, we have $L_y\subset L_x$ for all $y$
sufficiently close to $x$.
\end{lem}
\begin{proof}
The relation $v\in L_x$ is closed even when $f$ varies locally
uniformly, by \eqref{eq:rr-parallel} and continuity of Busemann
functions. Suppose there are $y_i\to x$ with $L_{y_i}\not\subset L_x$.
Put $z_i=\pi_{P_{L_x}}y_i$. Since $x\in P_{L_x}$, we have $z_i\to x$.
By \eqref{eq:rr-increase}, $L_{z_i}$ contains $L_{y_i}+L_x$, which
strictly contains $L_x$. Choose a unit vector in $L_{z_i}$
perpendicular to $L_x$. Any limit of a subsequence is both
perpendicular to $L_x$ and contained in $L_x$, a contradiction.
\end{proof}

\subsection{Parallel hyperplanes}
For fixed $f$, the subspaces $L_x$ with $|x,F|\geq a$ are proper
by \eqref{eq:rr-full}. By Lemma~\ref{lem:rr-countable} and second
countability, there are countably many points $y_j$ with
$|y_j,F|\geq a$ such that each of these subspaces $L_x$ is
contained in some $L_{y_j}$. For the hyperplanes we need a
finiteness assertion, since even a countable family of hyperplanes
could have dense union.

The argument is motivated by the proof of finiteness of maximal
singular spheres in the Tits boundary of a periodic flat
\cite[Proposition~4.6 and Corollary~4.8]{higherI}. Here the gain
in dimension in \eqref{eq:rr-increase} yields a uniform separation
estimate at the fixed distance $a$ from $F$.

Indeed, let $V,W$ be distinct linear hyperplanes in $\R^n$. If
$x\in P_V$, then $L_{\pi_{P_W}x}$ contains $V+W=\R^n$. By
\eqref{eq:rr-full}, the projection lies within distance $\Lambda$
of $F$. Thus
\[
  x\in P_V,\quad |x,F|=a
  \quad\Longrightarrow\quad |x,P_W|\geq a-\Lambda=2 .
\]
This estimate is independent of the angle between $V$ and $W$.
We will use it to enlarge a separated set if hyperplanes accumulate.

Fix a nonempty compact minimal translation-invariant subset
$\mathcal F\subset\mathcal F_n$ as in Section~\ref{sec:recurrent-flats}.
A property holds \emph{generically} if it holds on a dense
$G_\delta$ subset of $\mathcal F$. Changing the origin by $z$
replaces $C_x$ by $C_x-z$ and leaves $L_x$ unchanged. The coordinates $\rho(x)$ vary continuously
with $f$ and $x$, since $|\rho(x)|\leq |x,f(0)|$ and any limit of
nearest points is a nearest point for the limiting flat.

\begin{lem}\label{lem:rr-walls}
There is a finite family $\mathcal W$ of linear hyperplanes in $\R^n$
such that generically every hyperplane $V$ for which $P_V$ contains
a point at distance $a$ from $F$ belongs to $\mathcal W$.
\end{lem}
\begin{proof}
Denote the family of such hyperplanes by $\mathcal W(f)$ and put
\[
             \mathcal W=\bigcap_{h\in\mathcal F}
                                    \ol{\mathcal W(h)} .
\]
The closures are taken in the compact Grassmannian of hyperplanes
with the metric given by the operator norm of the difference of the
orthogonal projections. Thus each element of $\mathcal W$ can be
approximated by hyperplanes occurring on \emph{any} given flat in
the family. We first show that generically $\mathcal W(f)\subset
\mathcal W$, and then prove that every element of $\mathcal W$ is
isolated.

Choose a countable family of closed balls in the Grassmannian whose
interiors form a basis. Consider a ball $D$ in this family disjoint
from $\mathcal W(h)$ for some $h\in\mathcal F$. For each $l\in\N$
the set of $f\in\mathcal F$ for which there exist
\[
   V\in D,\quad x\in P_V,\quad |x,F|=a,\quad |x,f(0)|\leq l
\]
is closed. Indeed, for a convergent sequence of flats choose
convergent representatives and pass to limits of the hyperplanes
and the points $x$, using properness and closedness of the relation
$v\in L_x$. The set misses the dense translation orbit of $h$,
since $\mathcal W(h)$ is independent of the origin. Hence it is
nowhere dense. Every hyperplane outside $\mathcal W$ lies in some
such $D$. Taking all $D$ and $l$ proves the generic inclusion by
Baire's theorem.

Fix $V\in\mathcal W$. We maximize, over all $f\in\mathcal F$, the
cardinality of a $1$-separated set of points $x$ satisfying
\[
                  x\in P_V,\qquad |x,F|=a,\qquad \rho(x)=0.
\]
The cardinalities are uniformly bounded, since all the points lie
at distance $a$ from $f(0)$. A nonempty configuration exists.
Indeed, approximate $V$ by elements of $\mathcal W(h)$ for some
$h\in\mathcal F$. For each approximating hyperplane move the origin
to the projection of a corresponding point at distance $a$, and
pass to a limit of the parametrized flats together with the points.
Choose a maximizing $f$ and a configuration $x_1,\ldots,x_m$ on
this flat.

If $V$ were not isolated in $\mathcal W$, then
$\mathcal W\subset\ol{\mathcal W(f)}$ would give
$V_i\in\mathcal W(f)\setminus\{V\}$ tending to $V$ on this same
flat. Take $y_i\in P_{V_i}$
with $|y_i,F|=a$. Its projection may be arbitrarily far from
$f(0)$. We use the parallel directions to arrange that all $m+1$
points have the same projection.

Since $V+V_i=\R^n$, choose
\[
                  z_i\in V\cap(\rho(y_i)+V_i).
\]
Set
\[
       x_{i,j}=R_{x_j}(z_i),\qquad y_i'=R_{y_i}(z_i-\rho(y_i)).
\]
By the translation property proved above, all these points project
to $f(z_i)$ and remain at distance $a$ from $F$. The first $m$
points still belong to $P_V$ and their mutual distances are unchanged,
since we applied the same translation to all of them. As $y_i'$
belongs to $P_{V_i}$, the separation estimate gives
$|x_{i,j},y_i'|\geq2$ for every $j$.

Pass to a limit in $\mathcal F$ of the flats $\tau_{z_i}f$ together
with these $m+1$ points. They all project to the new origin. Since
$V_i\to V$, they all lie in $P_V$ for the limiting flat. This
contradicts maximality of $m$ over $\mathcal F$. Thus $\mathcal W$
is compact and discrete, hence finite.
\end{proof}

\subsection{Counting directions}
We now turn to rays. Write $\mathcal A=\{v:1\leq |v|\leq2\}$ and
$\lambda=\mathcal H^{n-1}$ on $\R^n$. For $l\in\N$ let $J_l(f)$
consist of the $v\in\mathcal A$ for which some
$x\in\ol B_l(f(0))$ satisfies
\[
                 |R_x(tv),F|\geq a\qquad\text{for all }t\geq0.
\]
The bound on the initial point allows us to count these directions
uniformly as the origin of $f$ varies. The idea is to associate to
each direction a segment of definite length in a bounded subset of
$\R^n$, in such a way that separated directions give separated
segments.

\begin{lem}\label{lem:rr-packing}
For each $l$ there is a constant $C_l$ such that
$\lambda(J_l(f))\leq C_l$ for all $f\in\mathcal F$.
\end{lem}
\begin{proof}
Choose a $1/2$-net of uniformly bounded cardinality in
$\ol B_l(f(0))$. Replacing a starting point by a point of the net
at distance at most $1/2$ moves the entire ray by at most $1/2$.
Thus it suffices to treat a fixed point $x$ of the net and all
$v\in\mathcal A$ with $|R_x(tv),F|\geq\Lambda+1$ for every $t\geq0$.

For $|x,f(0)|\leq l$ and $|x,F|\geq\Lambda+1$ we have
$\diam C_x\geq\eps_l>0$ uniformly in $f$ and $x$. To see this,
express the diameter as the largest width. By \eqref{eq:rr-support},
\[
       \diam C_x=\max_{|u|=1}\big(-\ell_x(u)-\ell_x(-u)\big).
\]
The right hand side is continuous in $(f,x)$ by continuity of
Busemann functions and compactness of the unit sphere. It is
positive by \eqref{eq:rr-full}, since a singleton $C_x$ would give
$L_x=\R^n$. The bound follows by compactness of the family of such
pairs modulo $G$.

For each of the directions under consideration apply this estimate
to $R_x(tv)$ with respect to the parametrization $\tau_{tv}f$.
Indeed, $|R_x(tv),f(tv)|\leq l$ and the distance to $F$ is still
at least $\Lambda+1$. Thus each of the nested compact sets
$C_{R_x(tv)}-tv$ has diameter at least $\eps_l$. Passing to a
limit of pairs of points realizing these diameters gives
$\diam C_x[v]\geq\eps_l$.

For $p\in C_x[v]$ and $q\in C_x[w]$, the two minimizing properties
in \eqref{eq:rr-support} give
\[
 \ip{p-q}{v}\leq0,\qquad \ip{p-q}{w}\geq0.
\]
Hence $\ip{p-q}{v-w}\leq0$ and
\[
 |(v-p)-(w-q)|^2
   =|v-w|^2+|p-q|^2-2\ip{p-q}{v-w}\geq |v-w|^2 .
\]
It follows that the sets $v-C_x[v]$ are separated by at least the
distances of their parameters. They lie in $\ol B_{l+2}(0)$ since
$C_x\subset\ol B_l(0)$, and each contains a segment of length
$\eps_l$ by convexity.

Choose a maximal $\delta$-separated family of these directions,
$0<\delta<1$, and denote its cardinality by $N$. On each of the
corresponding segments we can choose at least $\eps_l/\delta$
points at mutual distance at least $\delta$. All the chosen points
are $\delta$-separated. Comparing volumes of disjoint balls of
radius $\delta/2$ gives
\[
                  N\,\frac{\eps_l}{\delta}\leq C(l)\delta^{-n}.
\]
The $\delta$-balls about the chosen directions cover all directions
under consideration. Thus the sum of the $(n-1)$-st powers of their
diameters is bounded independently of $\delta$, as required.
\end{proof}

\subsection{Extending rays backwards}
Fix $l$. If $v\in J_l(f)$, then $v\in J_l(\tau_v f)$. Indeed,
replacing the initial point $x$ by $R_x(v)$ leaves us with a subray
which still stays at distance at least $a$ from $F$, and
$|R_x(v),f(v)|\leq |x,f(0)|\leq l$. We will show that for generic
$f$ this implication can be reversed for almost every direction
in $J_l(f)$, even after arbitrarily many steps. The initial point
is allowed to change at each step.

Put
\[
 \mathcal J=\{(f,v)\in\mathcal F\times\mathcal A:v\in J_l(f)\},
 \qquad S(f,v)=(\tau_v f,v).
\]
The set $\mathcal J$ is compact. In fact, for a convergent sequence
of pairs choose convergent representatives of the flats and pass
to a limit of the initial points. The defining inequalities pass
to the limit for every $t\geq0$. The map $S$ is a homeomorphism
of $\mathcal F\times\mathcal A$ and we have just seen that
$S\mathcal J\subset\mathcal J$.

\begin{lem}\label{lem:rr-backwards}
For generic $f\in\mathcal F$, $\lambda$-almost every $v\in J_l(f)$
satisfies $v\in J_l(\tau_{-kv}f)$ for all $k\in\N$.
\end{lem}
\begin{proof}
Fix $k\geq1$. A pair $(f,v)\in\mathcal J$ fails the assertion for
this $k$ precisely when it belongs to $\mathcal J\setminus S^k\mathcal J$.
Let $C$ be a compact subset of this difference and write
$C_f=\{v:(f,v)\in C\}$. We first estimate the integral of
$\lambda(C_{\tau_z f})$ as the origin $z$ ranges over a large
Euclidean ball $B_R=B_R(0)\subset\R^n$.

For $|z|\leq R$ any initial point within $l$ of $f(z)$ is within
$l+R$ of $f(0)$. Hence
\[
                     J_l(\tau_z f)\subset J_{\lceil l+R\rceil}(f).
\]
The set on the right has finite $\lambda$-measure by
Lemma~\ref{lem:rr-packing}. For fixed $f,R$ we restrict $\lambda$
to this single compact set in all integrals below, so that Fubini's
theorem applies.

For $R>2k$ and $0<s\leq R$ consider the set of pairs
\[
                D_s=\{(z,v):z\in B_s,\ v\in J_l(\tau_z f)\}.
\]
The map $(z,v)\mapsto(z+kv,v)$ takes $D_{R-2k}$ into $D_R$,
since $|v|\leq2$ and $S^k\mathcal J\subset\mathcal J$. It preserves
product measure, being a translation in $z$ for each fixed $v$.
Moreover, every pair $(z',v)$ in its image satisfies
$(\tau_{z'}f,v)\in S^k\mathcal J$, hence $v\notin C_{\tau_{z'}f}$.
Thus the pairs counted on the left below have total measure at
most the difference of the measures of $D_R$ and $D_{R-2k}$. We obtain
\begin{equation}\label{eq:rr-shell}
 \int_{B_R}\lambda(C_{\tau_z f})\,dz
 \leq\int_{B_R\setminus B_{R-2k}}\lambda(J_l(\tau_z f))\,dz
 =O_{k,l}(R^{n-1}),
\end{equation}
where the last estimate follows from Lemma~\ref{lem:rr-packing}.

We claim that $\lambda(C_f)=0$ generically. Suppose first that
$\lambda(C_h)\geq c>0$ for all $h$ in some nonempty open subset
$\mathcal U$ of $\mathcal F$. By minimality there are vectors
$z_1,\ldots,z_m$ such that the sets $\tau_{-z_j}\mathcal U$ cover
$\mathcal F$. Put $b=\max_j|z_j|$. For each $z\in B_{R-b}$ some
$z+z_j$ belongs to $B_R$ and satisfies $\tau_{z+z_j}f\in\mathcal U$.
Consequently
\[
 c\,\operatorname{vol}(B_{R-b})
 \leq \sum_{j=1}^m\int_{B_{R-b}}\lambda(C_{\tau_{z+z_j}f})\,dz
 \leq m\int_{B_R}\lambda(C_{\tau_z f})\,dz .
\]
This contradicts \eqref{eq:rr-shell} for large $R$.

To conclude the claim, for each integer $q\geq1$ consider the
condition that $C_f$ admit a finite open cover by sets of diameter
$<1/q$ with sum of $(n-1)$-st powers of diameters $<1/q$. This
condition is open in $f$ by compactness of $C$. Its failure gives
a positive lower bound for $\lambda(C_f)$ depending only on $q$
and $n$. Indeed, a countable cover by sets of diameter $<1/(2q)$
with sum $<1/(2q)$ could be enlarged slightly to an open cover
satisfying the two strict bounds, and then reduced to a finite
subcover. By the preceding paragraph the open condition is therefore
dense. Intersecting over $q$ proves the claim by Baire's theorem.

Finally, $\mathcal J\setminus S^k\mathcal J$ is a countable union
of compact sets. Applying the claim to these sets and taking all
$k\geq1$ proves the lemma.
\end{proof}

\begin{proof}[Proof of Proposition~\ref{prop:rr-rays}]
Choose $f$ satisfying Lemma~\ref{lem:rr-walls} and, for every
$l\in\N$, Lemma~\ref{lem:rr-backwards}. Take an open ball $U$ in
the interior of $\mathcal A$ disjoint from the finitely many
hyperplanes in $\mathcal W$.

Let $L_{y_j}$ be the countable family of proper subspaces chosen
after Lemma~\ref{lem:rr-countable} for this $f$. If $L_{y_j}$ is a
hyperplane, it belongs to $\mathcal W$, since the segment from $y_j$
to $\pi_F y_j$ lies in $P_{L_{y_j}}$ and meets the level set
$|\cdot,F|=a$. Thus only the $L_{y_j}$ of codimension at least two
can meet $U$. Let $E$ be the union in $U$ of these latter subspaces
and the exceptional sets in Lemma~\ref{lem:rr-backwards} for all
$l\in\N$. Then $\lambda(E)=0$.

Suppose $v\in U\setminus E$ belongs to $J_l(f)$. For every $k\geq1$
we can choose $x_k$ within $l$ of $f(-kv)$ such that the ray
$x_k\xi_v$ stays at distance at least $a$ from $F$. Put
\[
              c_k(t)=R_{x_k}((t+k)v),\qquad -k\leq t<\infty .
\]
Comparison with the ray from $f(-kv)$ gives
\[
         |c_k(t),f(tv)|\leq l,\qquad |c_k(t),F|\geq a
                         \qquad(t\geq-k).
\]
In particular $c_k(0)$ stays in a fixed compact ball. A subsequence
converges locally uniformly on $\R$ to a map $c_\infty$ which,
after reparametrization by arc length, is a line parallel to
$f(\R v)$. The point $y=c_\infty(0)$ satisfies $|y,F|\geq a$ and
$v\in L_y$, contrary to the choice of $U$ and $E$.

Thus $v\notin J_l(f)$ for every $l$. For any $x\in X$ we may take
$l\geq |x,f(0)|$, so the ray $x\xi_v$ comes within distance strictly
less than $a$ of $F$. The distance to $F$ is convex and bounded
above along this ray, hence nonincreasing. This proves the assertion.
\end{proof}

\section{Lifting a segment}\label{sec:rr-lift}

We return to the proof of Theorem~\ref{prop:rr-minimal} and to the
setting of Section~\ref{sec:euclidean-sections}. Recall that
$F_*=P(c)=\R^r$, $c(t)=te_1$, $o=c(0)$ and $\eta=c(+\infty)$.
Fix $f:\R^n\to X$ with image $F$, and $U,E$ as in
Proposition~\ref{prop:rr-rays}.

We move $\tits F$ into a small cone neighborhood of $\eta$. Since
$b_{\eta,o}$ vanishes on $\R e_2\subset F_*$, the corresponding
Busemann functions can be made arbitrarily small on bounded
segments of this line. We will derive a contradiction by lifting
a segment in the second coordinate direction.

\subsection{Sections in the flat}
Fix $v\in U\setminus E$ and $Q\in\mathcal Q_{\xi_v}$. The line
$f(\R v)$ lies in a section of $Q$. We claim that every such
section lies in $F$.

Indeed, the section is foliated by lines parallel to $f(\R v)$.
On each of these lines distance to $F$ is convex and bounded,
hence constant. Applying Proposition~\ref{prop:rr-rays} in the
positive direction shows that this constant is less than $a$.
The bound is independent of the line. Thus distance to $F$ is a
bounded convex function on the entire section, so again it is
constant. It vanishes on $f(\R v)$, proving the claim.

It follows that $Q$ restricts to an orthogonal projection on $F$
up to an isometry of the target. More precisely, for some linear
map $A:\R^n\to\R^r$ we have
\begin{equation}\label{eq:rr-linear}
           Qf(z)=Qf(0)+Az,\qquad AA^*=\id_{\R^r},
\end{equation}
where $A^*$ denotes the adjoint. To see this, let $W\subset\R^n$
be the $r$-plane through $0$ parametrizing the section. Identify
the target with $W$ by the isometry $Qf|_W$. If $p\in W$ is the
image of $z\in\R^n$, then
\[
           |p-tu|\leq |z-tu|\qquad(u\in W,\ t\in\R).
\]
Squaring and letting $t\to\pm\infty$ gives $\ip{p}{u}=\ip{z}{u}$
for every $u\in W$. Thus $p=\pr_W z$, as desired.

When $r<n$ we will complement the $r$ coordinates given by $A$
by projection onto a fixed $(n-r)$-plane. For this it suffices to
restrict the parameters to a smaller ball on which we can choose
$A$ close to a single map $A_0$. We do not need to choose $A$
continuously.

Take a finite $1/8$-net in the compact set of linear maps satisfying
$AA^*=\id_{\R^r}$, with the operator norm. For each member $A_0$
of the net consider the set of $v\in U$ for which there exist
$Q\in\mathcal Q_{\xi_v}$ and $A$ satisfying \eqref{eq:rr-linear}
and $\|A-A_0\|\leq1/8$. This set is closed in $U$. In fact, after
normalizing $Q(o)=0$, we may pass to limits of both $Q$ and $A$
by Lemma~\ref{lem:rr-sections} and compactness. These finitely
many closed sets cover $U\setminus E$, which is dense in $U$.
Hence they cover $U$, and one of them contains an open ball
$\Omega=B_R(v_0)$. Fix the corresponding $A_0$ and put
\[
                         V=\ker A_0 .
\]
In particular $\Omega$, $R$ and $V$ are fixed before we choose
the scale $L$ and the isometry $g$ below.

\subsection{Busemann functions on the flat}
Fix $L>0$. In $F_*$ consider the points
\[
                 z_0=o,\qquad z_j=Le_j\quad(1\leq j\leq r).
\]
We choose $g\in G$ moving $\tits F$ sufficiently close to $\eta$
that, with $x_j=g^{-1}z_j$, the following two estimates hold for
every $v\in\Omega$ and $Q\in\mathcal Q_{\xi_v}$,
\begin{equation}\label{eq:rr-choice}
 |b_{g\xi_v,o}(z_2)|<1,\qquad
 |Q(x_j)-Q(x_0)-LBe_j|<1\quad(1\leq j\leq r),
\end{equation}
where $B$ is an orthogonal map of $\R^r$ which may depend on $v$
and $Q$.

For the first estimate we use $b_{\eta,o}(z_2)=0$ and continuity
in the ideal point. For the second, observe that
\[
       Q\circ g^{-1}-Q(x_0)\in\mathcal Q_{g\xi_v}
\]
is normalized at $o$. If the second estimate failed for points
$g\xi_v$ arbitrarily close to $\eta$, we could choose a sequence
of such points converging to $\eta$ and corresponding normalized
maps for which no $B$ works. By Lemma~\ref{lem:rr-sections} a
subsequence converges to a map whose restriction to $F_*$ is an
orthogonal map $B$. Convergence at the finitely many $z_j$ gives
the estimate with this $B$ for all large indices, a contradiction.
Thus a single cone neighborhood of $\eta$ suffices for both
estimates. Apply Lemma~\ref{lem:rr-collapse} to $\tits F$ to
choose $g$ taking $\tits F$ into this neighborhood.

We regard the Busemann values as functions of $v$ and divide by
the scale $L$. By equivariance and the Busemann cocycle identity,
\[
 h_j(v):=-\frac{|v|}{L}b_{g\xi_v,o}(z_j)
        =\frac{\ell_{x_j}(v)-\ell_{x_0}(v)}{L}
                         \qquad(1\leq j\leq r).
\]
Put $h=(h_1,\ldots,h_r)$ and
\[
       H=(h,\pr_V):\Omega\longrightarrow\R^r\times V .
\]
By \eqref{eq:rr-support} these maps are Lipschitz. Since $|v|<2$,
the first estimate in \eqref{eq:rr-choice} gives
\[
                   |h_2(v)|<2/L\qquad(v\in\Omega).
\]
On the other hand, we will use the second estimate to show that
near each $v\in\Omega\setminus E$ the increments of $h$ are close
to those of $B^*A$. The extra coordinates $\pr_V$ then give us
control in all $n$ directions.

\begin{lem}\label{lem:rr-inverse}
For all sufficiently large $L$, the map $H$ admits a local
$2$-Lipschitz inverse at every $v\in\Omega\setminus E$.
\end{lem}
\begin{proof}
Fix $v\in\Omega\setminus E$. Choose $Q,A$ as in \eqref{eq:rr-linear}
with $\|A-A_0\|\leq1/8$ and let $B$ be as in \eqref{eq:rr-choice}.
For arbitrary $p_j\in C_{x_j}[v]$, $0\leq j\leq r$, put
\[
                 m_j=\frac{p_j-p_0}{L}\qquad(1\leq j\leq r).
\]
By \eqref{eq:rr-support}, the $p_j$ give supporting linear forms
for the functions $\ell_{x_j}$ at $v$. To control increments of
their differences we first show that $m_j$ is close to $A^*Be_j$,
uniformly in the choice of these supporting points.

Move the points $x_j$ the same distance towards $\xi_v$ and put
$y_j=R_{x_j}(tv)$. By Proposition~\ref{prop:rr-rays} we can choose
$t$ so large that $|y_j,F|<a$ for all $j$. The time may depend
on $v$ and the points $x_j$. Since $p_j+tv\in C_{y_j}$, we have
\[
       |p_j+tv-\rho(y_j)|<a,\qquad |y_j,f(p_j+tv)|<2a .
\]
In particular, the vectors $p_j-p_0$ describe the displacements
between these approximating points of $F$, independently of $t$.

We compare their lengths and their images under $Q$. First,
$|y_j,y_0|\leq |x_j,x_0|=L$ gives
\[
                 |p_j-p_0|\leq L+4a.
\]
Secondly, \eqref{eq:rr-ray-difference} gives
\[
       Q(y_j)-Q(y_0)=Q(x_j)-Q(x_0).
\]
Replacing $y_j$ and $y_0$ on the left by the two approximating
points in $F$ changes the difference by at most $4a$, and by
\eqref{eq:rr-linear} the new difference is $A(p_j-p_0)$. Using
\eqref{eq:rr-choice} on the right and dividing by $L$ we obtain
\[
            |m_j|\leq 1+4a/L,\qquad |Am_j-Be_j|\leq(4a+1)/L .
\]
Since $A^*$ is isometric, these estimates force $m_j$ to be close
to $A^*Be_j$. Indeed,
\[
\begin{aligned}
 |m_j-A^*Be_j|^2
   &= |m_j|^2+1-2\ip{Am_j}{Be_j}\\
   &\leq 2(8a+1)/L+16a^2/L^2 .
\end{aligned}
\]

Choose $L$ so large that the last bound is less than $1/(64r)$.
This choice is independent of $v$. Since the estimate holds for
\emph{every} choice of $p_j$ and $p_0$, upper semicontinuity of the
sets $C_x[v]$ gives a neighborhood of $v$ in which
\[
 \left|\frac{p_j-p_0}{L}-A^*Be_j\right|<\frac{1}{8\sqrt r}
     \qquad\big(p_j\in C_{x_j}[w],\ p_0\in C_{x_0}[z]\big)
\]
for any two parameters $w,z$ in the neighborhood. Here $A$ and $B$
are fixed at $v$. The parameters $w,z$ may vary independently and
may belong to $E$.

To pass to increments, observe that for any $x\in X$,
\eqref{eq:rr-support} gives
\[
 \ip{p_w}{w-z}\leq\ell_x(w)-\ell_x(z)
        \leq\ip{p_z}{w-z},\qquad p_u\in C_x[u].
\]
The lower bound for $x_j$ and the upper bound for $x_0$ give a
lower bound for $h_j(w)-h_j(z)$ involving precisely the points
$p_j\in C_{x_j}[w]$ and $p_0\in C_{x_0}[z]$ above. Interchanging
$w$ and $z$ gives the other bound. We conclude that
\[
 |h_j(w)-h_j(z)-\ip{A^*Be_j}{w-z}|
                         \leq |w-z|/(8\sqrt r).
\]
Taking the Euclidean norm of the $r$ coordinate estimates shows
that $h-B^*A$ is $1/8$-Lipschitz near $v$. Since
$\|A-A_0\|\leq1/8$, the map $H$ differs from
\[
                  (B^*A_0,\pr_V):\R^n\longrightarrow\R^r\times V
\]
by a $1/4$-Lipschitz map near $v$. This linear map is an isometry,
since $A_0$ maps $V^\perp$ isometrically onto $\R^r$ and vanishes
on $V$.

In these isometric coordinates write $H=\id+e$. On a sufficiently
small closed ball about $v$ the map $w\mapsto y-e(w)$ is a
contraction and takes the ball into itself for $y$ close to $H(v)$.
Its unique fixed point gives the local inverse. The inverse is
$2$-Lipschitz since $|H(w)-H(z)|\geq\frac34|w-z|$ on this ball.
\end{proof}

\begin{proof}[Conclusion of the proof of Theorem~\ref{prop:rr-minimal}]
The local inverses have a common Lipschitz bound, but their domains
may be arbitrarily small. To obtain a definite variation of $h_2$
we continue a local inverse along a segment parallel to $u=(e_2,0)$.
We choose the line containing the segment to avoid $H(E\cap\Omega)$.

Take $L$ as in Lemma~\ref{lem:rr-inverse} with $4/L<R/8$.
Since $H$ is Lipschitz and $\mathcal H^{n-1}(E)=0$, the orthogonal
projection of $H(E\cap\Omega)$ to $u^\perp$ has zero
$(n-1)$-dimensional measure. On the other hand, $B_{R/2}(v_0)$
contains a point outside $E$, so Lemma~\ref{lem:rr-inverse} implies
that $H(B_{R/2}(v_0))$ has nonempty interior. Its projection to
$u^\perp$ therefore has positive $(n-1)$-dimensional measure.
Choosing a point of the second projection outside the first gives
$v_*\in B_{R/2}(v_0)$ such that
\[
              \big(H(v_*)+\R u\big)\cap H(E\cap\Omega)=\varnothing .
\]

Starting at $v_*$, lift the segment
\[
          t\longmapsto H(v_*)+tu,\qquad 0\leq t\leq R/8,
\]
by the local inverses. Local uniqueness makes any two lifts starting
at $v_*$ agree on their common interval of definition. The maximal
lift is locally $2$-Lipschitz, hence $2$-Lipschitz on its interval
of definition.
It stays within $R/4$ of $v_*$ and thus in $\ol B_{3R/4}(v_0)$.
If it is defined on $[0,s)$ for some $s\leq R/8$, it has a limit
in $\Omega$ at $s$. By continuity of $H$ and the choice of the
line, this limit is outside $E$. The local inverse there extends
the lift to $s$ and beyond if $s<R/8$. Thus the entire segment
lifts.

Along this lift $h_2$ increases by $R/8$. But $|h_2|<2/L$ on
$\Omega$, so its variation between any two points is less than
$4/L<R/8$. This contradiction proves the theorem.
\end{proof}

\end{document}